\documentclass[11pt]{amsart}
\usepackage{amsmath, amssymb, amscd, mathrsfs, url, pinlabel,verbatim}
\usepackage[pagebackref,hidelinks]{hyperref}
\usepackage[margin=1in,marginparwidth=0.75in,centering,letterpaper,dvips]{geometry}
\usepackage{color,dcpic,latexsym,graphicx,epstopdf,comment}
\usepackage[all]{xy}
\usepackage[dvipsnames]{xcolor}
\usepackage{tikz,tikz-cd,pgfplots}
\usepackage{upquote,tabularx,textcomp}
\usepackage[shortlabels]{enumitem}
\usepackage{mathtools}
\usepackage[color=blue!20!white,textsize=tiny]{todonotes}

\title{Fixed points of spherical L-space braids}

\author[John A. Baldwin]{John A. Baldwin}
\address{Department of Mathematics \\ Boston College}
\email{john.baldwin@bc.edu}

\author[Steven Sivek]{Steven Sivek}
\address{Department of Mathematics \\ Imperial College London}
\email{s.sivek@imperial.ac.uk}

\makeatletter
\newtheorem*{rep@theorem}{\rep@title}
\newcommand{\newreptheorem}[2]{%
\newenvironment{rep#1}[1]{%
 \def\rep@title{#2 \ref{##1}}%
 \begin{rep@theorem}}%
 {\end{rep@theorem}}}
\makeatother

\newtheorem {theorem}{Theorem}
\newreptheorem{theorem}{Theorem}
\newtheorem {lemma}[theorem]{Lemma}
\newtheorem {proposition}[theorem]{Proposition}
\newtheorem {corollary}[theorem]{Corollary}

\newtheorem {setup}[theorem]{Setup}
\numberwithin{equation}{section}
\numberwithin{theorem}{section}

\theoremstyle{definition}
\newtheorem{definition}[theorem]{Definition}

\newtheorem{remark}[theorem]{Remark}
\newtheorem*{remark*}{Remark}

\newlist{pcases}{enumerate}{1}
\setlist[pcases]{
  label=\bf{Case~\arabic*:}\protect\thiscase.~,
  ref=\arabic*,
  align=left,
  labelsep=0pt,
  leftmargin=0pt,
  labelwidth=0pt,
  parsep=0pt
}
\newcommand{\case}[1][]{%
  \if\relax\detokenize{#1}\relax
    \def\thiscase{}%
  \else
    \def\thiscase{~#1}%
  \fi
  \item
}

\newcommand{\Z}{\mathbb{Z}}

\newcommand{\R}{\mathbb{R}}

\newcommand{\F}{\mathbb{F}}

\newcommand{\spc}{\operatorname{Spin}^c}
\newcommand{\spinc}{\mathfrak{s}}

\newcommand{\rank}{\operatorname{rank}}

\newcommand{\Aut}{\operatorname{Aut}}

\newcommand{\cD}{\mathcal{D}}

\newcommand{\cF}{\mathcal{F}}

\DeclareMathOperator{\Span}{span}
\DeclareMathOperator{\Fix}{Fix}
\DeclareMathOperator{\Mod}{Mod}

\newcommand\hfk{\mathit{HFK}}

\newcommand\hfkhat{\widehat{\hfk}}

\DeclareFontFamily{U}{mathx}{\hyphenchar\font45}
\DeclareFontShape{U}{mathx}{m}{n}{
      <5> <6> <7> <8> <9> <10>
      <10.95> <12> <14.4> <17.28> <20.74> <24.88>
      mathx10
      }{}
\DeclareSymbolFont{mathx}{U}{mathx}{m}{n}
\DeclareFontSubstitution{U}{mathx}{m}{n}
\DeclareMathAccent{\widecheck}{0}{mathx}{"71}

\newcommand{\inr}{\operatorname{int}}

\newcommand{\hfhat}{\widehat{\mathit{HF}}}

\newcommand{\cfsymp}{\mathit{CF}^{\mathrm{symp}}}
\newcommand{\hfsymp}{\mathit{HF}^{\mathrm{symp}}}

\newcommand{\tr}{\operatorname{tr}}

\newcommand{\pt}{\mathrm{pt}}

\makeatletter
\DeclareFontFamily{OMX}{MnSymbolE}{}
\DeclareSymbolFont{MnLargeSymbols}{OMX}{MnSymbolE}{m}{n}
\SetSymbolFont{MnLargeSymbols}{bold}{OMX}{MnSymbolE}{b}{n}
\DeclareFontShape{OMX}{MnSymbolE}{m}{n}{
    <-6>  MnSymbolE5
   <6-7>  MnSymbolE6
   <7-8>  MnSymbolE7
   <8-9>  MnSymbolE8
   <9-10> MnSymbolE9
  <10-12> MnSymbolE10
  <12->   MnSymbolE12
}{}
\DeclareFontShape{OMX}{MnSymbolE}{b}{n}{
    <-6>  MnSymbolE-Bold5
   <6-7>  MnSymbolE-Bold6
   <7-8>  MnSymbolE-Bold7
   <8-9>  MnSymbolE-Bold8
   <9-10> MnSymbolE-Bold9
  <10-12> MnSymbolE-Bold10
  <12->   MnSymbolE-Bold12
}{}

\let\llangle\@undefined
\let\rrangle\@undefined
\DeclareMathDelimiter{\llangle}{\mathopen}%
                     {MnLargeSymbols}{'164}{MnLargeSymbols}{'164}
\DeclareMathDelimiter{\rrangle}{\mathclose}%
                     {MnLargeSymbols}{'171}{MnLargeSymbols}{'171}
\makeatother

\newcounter{desccount}

\newcommand{\descref}[1]{\hyperref[#1]{#1}}

\usetikzlibrary{calc,intersections}
\tikzset{every picture/.style=thick}
\tikzset{link/.style = { white, double = black, line width = 1.75pt, double distance = 1.25pt, looseness=1.75 }}
\tikzset{crossing/.style = {draw, circle, dotted, minimum size=0.5cm, inner sep=0, outer sep=0}}
\pgfplotsset{compat=1.12}

\begin{document}

\begin{abstract}
Any knot in $S^1\times S^2$ that admits Dehn surgeries to a Heegaard Floer L-space is known to be the closure of a spherical braid.  In this paper we determine the symplectic Floer homology of the corresponding braid monodromy, proving that the Nielsen--Thurston representative of its isotopy class has exactly two fixed points.  Using this, we classify all of the hyperbolic L-space knots in $S^1\times S^2$ that have order at most $5$, meaning homologous to at most five times a generator of $H_1(S^1\times S^2) \cong \Z$: there is exactly one infinite family of hyperbolic L-space knots, all of order exactly $5$.  We conclude that any knot of order at most $5$ in $S^1\times S^2$ with a longitudinal lens space surgery must be doubly primitive, proving a conjecture of Baker, Buck, and Lecuona.
\end{abstract}

\maketitle

\section{Introduction}

Let $K$ be a knot in $S^1\times S^2$ with a nontrivial lens space surgery, say of slope $r$.  If the complement of $K$ is not Seifert fibered, then the cyclic surgery theorem \cite{cgls} says that $r$ has distance $1$ from the meridian of $K$; we call such slopes \emph{longitudinal}.  It is known exactly which lens spaces arise from longitudinal surgeries on knots in $S^1\times S^2$: as explained by Greene \cite[\S1.5]{greene-lens}, such lens spaces must bound rational homology balls, meaning that they fall into one of several families determined by Lisca \cite{lisca-ribbon}, and Rasmussen observed that all lens spaces in these families are realized.  See \cite[Theorem~1.2]{baker-buck-lecuona} for a complete list.  

Despite this, we still do not know which \emph{knots} in $S^1\times S^2$ have longitudinal lens space surgeries.  The $S^1\times S^2$ analogue of the Berge conjecture \cite[Conjecture~1.9]{greene-lens} asserts that any such knot $K$ is \emph{doubly primitive}.  This means that $K$ lies on a genus-2 Heegaard surface $\Sigma$ for $S^1\times S^2$, and each handlebody bounded by $\Sigma$ has a compressing disk $D$ whose boundary $\partial D \subset \Sigma$ meets $K$ transversely in a single point; in this case $\Sigma$-framed surgery on $K$ will produce a lens space.  The doubly primitive knots in $S^1\times S^2$ have been completely classified by Baker, Buck, and Lecuona \cite[Theorem~1.13]{baker-buck-lecuona}.

One motivating goal of this paper is to show that this construction accounts for all lens space surgeries on knots of sufficiently low order in $S^1\times S^2$.  We say that $K \subset S^1\times S^2$ has \emph{order} $n \geq 0$ if $K$ is homologous to $n[S^1\times\{\pt\}]$; then any longitudinal surgery on $K$ has first homology of order $n^2$.  We prove the following.

\begin{theorem} \label{thm:main-doubly-primitive}
Let $K \subset S^1\times S^2$ be a knot of order at most $5$ with a longitudinal lens space surgery.  Then $K$ is doubly primitive.
\end{theorem}

Baker, Buck, and Lecuona \cite[Theorem~1.18]{baker-buck-lecuona} classified the non-hyperbolic knots in $S^1\times S^2$ with longitudinal lens space surgeries: they are all torus knots or $(2,\pm1)$-cables of torus knots.  In the hyperbolic case, they conjectured \cite[Conjecture~1.20]{baker-buck-lecuona} that the lens spaces of smallest order that are achievable by such surgeries are $L(25,7)$ and $L(25,9)$, and that up to homeomorphism there are precisely two order-5 hyperbolic knots in $S^1\times S^2$ with lens space surgeries.  (In fact they present three such knots, but two of them are isotopic, and the third is orientation-reversing homeomorphic to the other two.  In each case the complement is the hyperbolic census manifold \texttt{m043}.)  Theorem~\ref{thm:main-doubly-primitive} thus resolves \cite[Conjecture~1.20]{baker-buck-lecuona}.

Baker, Buck, and Lecuona also showed that the surgery dual of a doubly primitive knot is a \emph{simple} knot in the corresponding lens space \cite[Theorem~1.6]{baker-buck-lecuona}.  Conversely, Greene, Liang, and Luecke \cite[Theorem~1.5]{greene-liang-luecke} have recently shown that the simple knots in lens spaces that have longitudinal $S^1\times S^2$ surgeries are precisely the ones dual to doubly primitive knots.  We can therefore state a dual version of Theorem~\ref{thm:main-doubly-primitive} as follows.

\begin{theorem}
Let $K$ be a knot in a lens space $L(p,q)$ where $p < 36$, and suppose that $K$ has a longitudinal $S^1\times S^2$ surgery.  Then $K$ is a simple knot.
\end{theorem}

Theorem~\ref{thm:main-doubly-primitive} follows from the more general study of knots in $S^1\times S^2$ with \emph{L-space} surgeries.  An L-space is a rational homology 3-sphere $Y$ whose Heegaard Floer homology satisfies $\hfhat(Y;\F) \cong \F^{|H_1(Y;\Z)|}$, where $\F = \Z/2\Z$ here and throughout this paper.  All lens spaces are L-spaces, so we classify all L-space knots of order at most $5$ in $S^1\times S^2$:

\begin{theorem} \label{thm:main-lspace-order-5}
Let $K \subset S^1\times S^2$ be a hyperbolic L-space knot of order at most $5$.  Then $K$ has order equal to $5$, and its exterior is homeomorphic to that of a twisted torus knot, realized as the closure of the spherical 5-braid
\[ (\sigma_4\sigma_3\sigma_2\sigma_1)^2 \sigma_4^{2n} \in B_5(S^2) \]
for some integer $n \geq 1$.
\end{theorem}

\begin{remark}
Gillespie \cite[Theorem~1.4]{gillespie} proved that all of the twisted torus knots in Theorem~\ref{thm:main-lspace-order-5} are indeed L-space knots.
\end{remark}

Theorem~\ref{thm:main-doubly-primitive} follows quickly once we observe that all of the knots in Theorem~\ref{thm:main-lspace-order-5} have tunnel number one, and tunnel number one knots are known to satisfy the Berge conjecture by work of Li, Moriah, and Pinsky \cite{li-moriah-pinsky}.

The proof of Theorem~\ref{thm:main-lspace-order-5} relies on the relationship between the knot Floer homology of a nullhomologous knot and the symplectic Floer homology of its monodromy, as established by Ni \cite{ni-fixed} following work of Lee--Taubes \cite{lee-taubes} and also by Ghiggini--Spano \cite{ghiggini-spano}.  An L-space knot $K \subset S^1\times S^2$ is known to be isotopic to the closure of a spherical braid, by work of Ni--Vafaee \cite{ni-vafaee} and Baker--Buck--Lecuona \cite{baker-buck-lecuona}.  This means that its exterior fibers over $S^1$ with planar fibers, so the same is true of its surgery dual $\tilde{K}$ in an L-space $Y$, and we wish to understand the monodromy of this fibration.

The problem is that $\tilde{K}$ is only \emph{rationally} nullhomologous, with planar \emph{rational} Seifert surface $P$, so we cannot directly use $\hfkhat(Y,\tilde{K})$ to understand the monodromy.  We instead study a certain nullhomologous cable $\tilde{K}_{1,n} \subset Y$ of $\tilde{K}$, which still fibers over the circle; by construction its fiber $F$ contains a copy of the planar surface $P$, and its monodromy $\phi$ restricts to $P$ as the original monodromy coming from the spherical braid.  We can recover just enough of $\hfkhat(Y,\tilde{K}_{1,n})$ to determine the symplectic Floer homology of $\phi$, and then use work of Cotton-Clay \cite{cotton-clay} to count the fixed points of the braid action on $P$.  We deduce the following, a combination of Theorems~\ref{thm:hfsymp-computation} and \ref{thm:two-fixed}.

\begin{theorem} \label{thm:two-fixed-main}
Let $\beta$ be a spherical $n$-braid whose closure is an L-space knot $K$ in $S^1\times S^2$.  Then the action of $\beta$ on $(S^2,n)$ is isotopic to a homeomorphism $\phi$ that has exactly two fixed points.  If $K$ is hyperbolic, then we can take $\phi$ to be the pseudo-Anosov map in its isotopy class.
\end{theorem}

\begin{remark}
Any spherical braid with connected closure has at least two fixed points, so the bound of Theorem~\ref{thm:two-fixed-main} is optimal.  See Proposition~\ref{prop:two-optimal} for details.
\end{remark}

When a spherical braid $\beta$ as in Theorem~\ref{thm:two-fixed-main} has $n \leq 5$ strands, and hence corresponds to an L-space knot of order $n$, we lift the braid monodromy to a suitable branched double cover of $S^2$, and so reduce the identification of $\beta$ to a question about pseudo-Anosov maps with very few fixed points on a surface of genus at most $2$.  In the case $n=5$ we end up studying pseudo-Anosov maps with no fixed points on a once-punctured surface of genus $2$, and these were analyzed by Farber, Reinoso, and Wang \cite{frw-cinquefoil}, from whose work we can read off the complete list in Theorem~\ref{thm:main-lspace-order-5}.

In another direction, Theorem~\ref{thm:two-fixed-main} can be applied to study L-space satellite knots in $S^3$.  We will call a knot $P \subset S^1\times D^2$ a \emph{pattern knot} if its complement has incompressible boundary, or equivalently if it is not contained in a ball.  We say that such $P$ is an \emph{L-space pattern} if there is some companion $C \subset S^3$ such that the satellite $P(C)$ is an L-space knot.  Building on work of Hom \cite{hom-satellites} and Hanselman--Rasmussen--Watson \cite{hrw}, Baker and Motegi \cite{baker-motegi-twist} showed that L-space pattern knots must be particularly simple:

\begin{theorem}[{\cite[Theorem~1.17]{baker-motegi-twist}}] \label{thm:lspace-pattern-braided}
If $P \subset S^1\times D^2$ is an L-space pattern, then $P$ is isotopic to the closure of some braid $\beta \in B_n(D^2)$.
\end{theorem}

Fixing an embedding $\iota : (D^2,n) \hookrightarrow (S^2,n)$ gives us a surjection $\iota_*: B_n(D^2) \twoheadrightarrow B_n(S^2)$, and then any L-space pattern is the closure of a braid $\beta \in B_n(D^2)$ by Theorem~\ref{thm:lspace-pattern-braided}, hence produces a spherical braid closure
\[ \widehat{\iota_*(\beta)} \subset S^1 \times S^2. \]
We apply results from \cite{hom-satellites, baker-motegi-twist} to see that $\widehat{\iota_*(\beta)}$ is an L-space knot, and then use Theorem~\ref{thm:two-fixed-main} to conclude the following.

\begin{theorem} \label{thm:satellite-pattern-fixed-main}
Let $P \subset S^1\times D^2$ be an L-space pattern, realized as the closure of a braid $\beta \in B_n(D^2)$.  Then the corresponding spherical braid action
\[ \iota_*(\beta) : (S^2, n) \to (S^2, n) \]
is isotopic to a homeomorphism with exactly two fixed points.
\end{theorem}

The alert reader might recall from \cite{ni-fixed, ghiggini-spano} that the monodromy of an L-space knot $K$ in $S^3$ is not supposed to have any fixed points at all.  This does not contradict Theorem~\ref{thm:satellite-pattern-fixed-main}, however, because the braid action associated to the satellite pattern is not part of the fibration $S^3 \setminus K \to S^1$.  The disk on which this braid acts is transverse to the fiber surface of $K$, and so Theorem~\ref{thm:satellite-pattern-fixed-main} appears to present genuinely new information about L-space satellite patterns.

\begin{remark}
We expect that the approach used to prove Theorem~\ref{thm:two-fixed-main} can be adapted to determine the number of fixed points of the monodromies of rationally fibered L-space knots, either in lens spaces or in arbitrary L-spaces. More generally, an extension of our approach can probably be used to read off the number of fixed points of the monodromy of any rationally fibered knot from its knot Floer homology. We leave these for other humans to think about.
\end{remark}

\subsection*{Organization}
In \S\ref{sec:hfk} we determine the topmost knot Floer homology groups of an L-space knot in $S^1\times S^2$, which we then use in \S\ref{sec:fixed} to count fixed points of its monodromy, proving Theorem~\ref{thm:two-fixed-main}.  We use this count in \S\ref{sec:two} to classify L-space knots of order 5 in $S^1\times S^2$, establishing Theorem~\ref{thm:main-lspace-order-5}, and in \S\ref{sec:lens-surgeries} we deduce Theorem~\ref{thm:main-doubly-primitive}.  We conclude in \S\ref{sec:satellite} by applying the results of \S\ref{sec:fixed} to prove Theorem~\ref{thm:satellite-pattern-fixed-main}, about braided patterns of L-space satellite knots in $S^3$.

\subsection*{Acknowledgments}
We thank Yi Ni for asking the first author about fixed points of spherical L-space  braids at AIM in 2023, and Jonathan Hanselman, Matt Hedden, Tye Lidman, and Liam Watson for helpful discussions.

JAB was supported by NSF Grant DMS-2506250 and a Simons Fellowship.  SS was supported by the Engineering and Physical Sciences Research Council [grant number UKRI1016]. No data were created or analyzed in this work.  No generative AI was used at any point in this work.

\section{Knot Floer homology of knots dual to spherical braids} \label{sec:hfk}

Our goal in this section is to understand something about knot Floer homology for spherical braid closures in $S^1\times S^2$.  We will study the case where these are knots with L-space surgeries, in which case we will ultimately attempt to compute $\hfkhat$ of (suitable cables of) the dual knots inside those lens spaces.  Keeping in mind that we are specifically interested in L-space surgeries, we can safely restrict our attention to spherical braid closures, because in fact every L-space knot in $S^1\times S^2$ is a spherical braid closure.

\begin{proposition} \label{prop:spherical-braid}
Let $K \subset S^1 \times S^2$ be a knot with a nontrivial L-space surgery.  Then $K$ is isotopic to a spherical braid closure, and every nontrivial surgery on $K$ is an L-space.
\end{proposition}

\begin{proof}
Ni and Vafaee \cite[Theorem~1.1]{ni-vafaee} proved that the exterior $E_K = S^1 \times S^2 \setminus N(K)$ is fibered, generalizing work of Cebanu \cite[Theorem~3.7.1]{cebanu} in the case where $K$ has a longitudinal lens space surgery.  Now $K$ must be homologically essential in $S^1\times S^2$, since otherwise the L-space surgery would have first homology of the form $\Z \oplus \Z/n\Z$ and so not be a rational homology sphere.  Baker, Buck, and Lecuona \cite[Lemma~1.16]{baker-buck-lecuona} then proved that since $K$ is essential with fibered exterior, it must be isotopic to a spherical braid.

We have now shown that $K$ has genus $0$, meaning that $H_2(E_K, \partial E_K)$ is generated by a planar surface.  Then a result of Rasmussen and Rasmussen \cite[Proposition~1.9]{rasmussen-rasmussen} says that $E_K$ is Floer simple and satisfies a relation $\cD^\tau_{>0}(E_K) = \emptyset$.  The invariant $\cD^\tau_{>0}(E_K)$ is defined in \cite[Definition~1.5]{rasmussen-rasmussen}; we will not repeat it here, but merely note that by \cite[Theorem~1.6]{rasmussen-rasmussen}, it follows that every Dehn filling of $E_K$ other than the meridional $S^1\times S^2$ filling is an L-space.
\end{proof}

Given $K$ corresponding to a spherical braid as in Proposition~\ref{prop:spherical-braid}, we will examine the dual knot $\tilde{K}$ in the corresponding L-space.  In \S\ref{ssec:fibered-cable} we will construct a nullhomologous cable of $\tilde{K}$ that is fibered in this L-space, and compute the leading terms of its Alexander polynomial.  Then in \S\ref{ssec:hfk-cable} we will determine the corresponding knot Floer homology groups of this cable, which we will need in \S\ref{sec:fixed} to prove Theorem~\ref{thm:two-fixed-main}.

\subsection{Fibered cables of dual knots} \label{ssec:fibered-cable}

Let $K$ be an L-space knot in $S^1 \times S^2$.  Proposition~\ref{prop:spherical-braid} tells us that $K$ is a spherical braid, say of braid index $n$; we will assume $n\geq 2$, since the case $n=1$ is not interesting.  The meridian $\mu_K$ is a rational longitude of the exterior $E_K$, and we let $\lambda_K \subset \partial E_K$ be any slope that is geometrically dual to $\mu_K$.  We will write
\[ \tilde{K} \subset Y \]
for the core of the filling along $\lambda_K$, which is necessarily an L-space by Proposition~\ref{prop:spherical-braid}; then $\tilde{K}$ has meridian $\tilde\mu = \lambda_K$ and rational longitude $\tilde\lambda = \mu_K$.  The original knot $K$ has a planar rational Seifert surface $P$ whose boundary consists of $n$ copies of $\mu_K$, or equivalently the dual knot $\tilde{K}$ has rational Seifert surface $P$ with $\partial P$ consisting of $n$ copies of $\tilde\lambda$.

\begin{definition} \label{def:dual-cable}
Let $K \subset S^1\times S^2$ be an L-space knot, and suppose that $K$ is a spherical braid of index $n \geq 2$.  Let $Y$ be the result of a longitudinal surgery along $K$, and let $\tilde{K}$ denote the dual knot to $K$ inside $Y$, with meridian $\tilde\mu$ and rational longitude $\tilde\lambda$.  Then we will write
\[ \tilde{K}_{1,n} \subset Y \]
to denote the cable of $\tilde{K}$ with cabling slope $\tilde\mu + n\tilde\lambda$.
\end{definition}

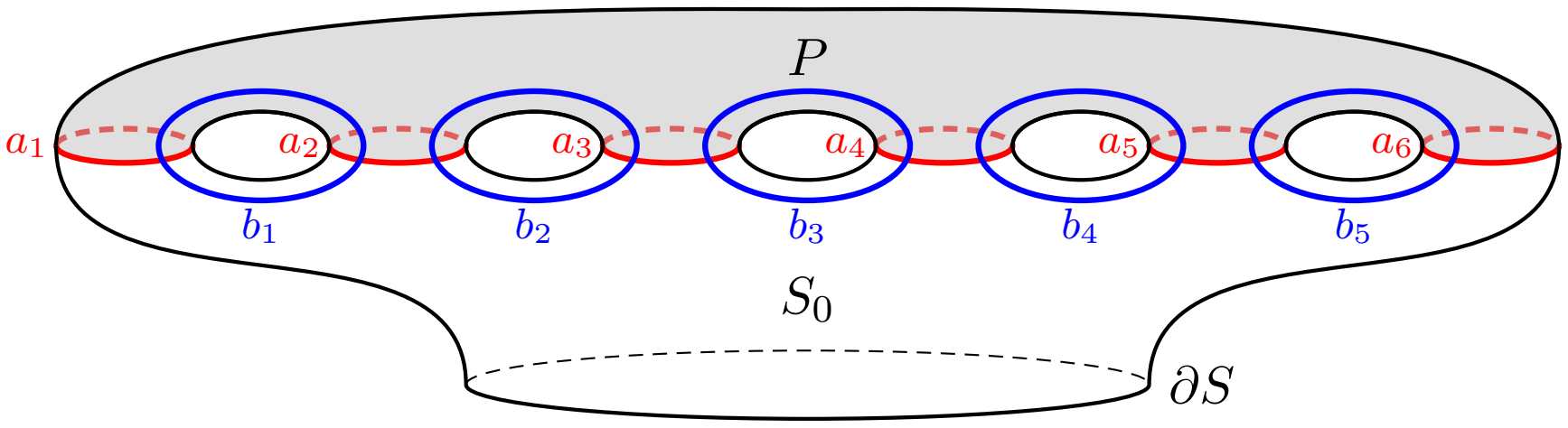
\begin{figure}
\begin{tikzpicture}
\foreach \i in {1,3,5,7,9,11} {
  \draw[very thick,densely dashed,red] (\i,0) ++(-1.5,0) arc (180:0:0.5 and 0.125);
}
\draw[fill=gray!50, fill opacity=0.5] (-0.5,0) to[out=90,in=180,looseness=0.5] ++(5.5,1) to[out=0,in=90,looseness=0.5] ++(5.5,-1)
  \foreach \i in {1,...,5} { arc (0:-180:0.5 and 0.125) arc (0:180:0.5 and 0.25) } arc (0:-180:0.5 and 0.125);
\node at (5,0.65) {$P$};
\foreach \i in {1,...,6} { \draw[very thick,red] (2*\i-1,0) ++(-1.5,0) node[left, inner sep=1pt] {\footnotesize$a_{\i}$} arc (180:360:0.5 and 0.125); }
\foreach \i in {1,3,5,7,9} { \draw (\i,0) ellipse (0.5 and 0.25); }
\foreach \i in {1,...,5} {
  \draw[very thick, blue] (2*\i,0) ++ (-1,0) ellipse (0.75 and 0.4) ++(0,-0.4) node[below, inner sep=1pt] {\footnotesize$b_{\i}$};
}
\draw (-0.5,0) to[out=-90,in=90] ++(3,-1.75) ++(5,0) node[right] {$\partial S$} to[out=90,in=-90] ++(3,1.75);
\draw (5,-1.75) ++(-2.5,0) arc (180:360:2.5 and 0.25);
\draw[thin,densely dashed] (5,-1.75) ++(-2.5,0) arc (180:0:2.5 and 0.25);
\node at (5,-1.125) {$S_0$};
\end{tikzpicture}
\caption{The fiber surface $S = P \cup S_0$ of the cabled knot $\tilde{K}_{1,n}$, shown here when $n=6$.} \label{fig:cable-fiber}
\end{figure}

The cable $\tilde{K}_{1,n}$ is an \emph{integrally} fibered knot, as argued e.g.~in \cite[Lemma~3.2]{baker-etnyre}: the fiber surface $S$ can be built by taking a meridional disk for $\tilde{K}$ and attaching it to $P$ via $n$ bands, one per component of $\partial P$, so that its Euler characteristic is
\[ 1 - 2g(S) = \underbrace{\chi(P)}_{=2-n} + 1 - n = 3 - 2n, \]
or $g(S) = n - 1$.  We will write 
\[ S = P \cup S_0, \]
where $S_0$ consists of the meridional disk and $n$ bands, as shown in Figure~\ref{fig:cable-fiber}.

We observe that the monodromy
\[ \phi: S \to S \]
of $\tilde{K}_{1,n}$ restricts to a periodic map
\[ \phi|_{S_0} : S_0 \to S_0 \]
that rotates the $n$ components of $\partial P \subset S_0$ with order $n$, while fixing the remaining component $\partial S_0 = \tilde{K}_{1,n}$ setwise.  At the same time, its restriction
\[ \phi|_P : P \to P \]
is precisely the monodromy of the fibration $E_K \cong E_{\tilde{K}} \to S^1$.

\begin{lemma} \label{lem:cable-alexander}
Let $K \subset S^1\times S^2$ be a spherical braid of index $n \geq 2$, and $Y$ the result of a longitudinal L-space surgery arong $K$.  Then the knot $\tilde{K}_{1,n} \subset Y$ has Alexander polynomial of the form
\[ \Delta_{\tilde{K}_{1,n}}(t) = t^{n-1} + 2 t^{n-2} + O(t^{n-3}) \]
up to an overall sign.
\end{lemma}

\begin{proof}
Since $\tilde{K}_{1,n}$ is fibered, with fiber surface $S$ of genus $n-1$, its Alexander polynomial is (up to sign) equal to the characteristic polynomial of the monodromy action
\[ \phi_*: H_1(S;\Z) \to H_1(S;\Z), \]
which has the form $t^{n-1} - \tr(\phi_*)t^{n-2} + \dots$.  It will therefore suffice to show that $\tr(\phi_*) = -2$.

We label the oriented components of $\partial P \subset S$ as $a_1,\dots,a_n$ so that the monodromy $\phi$ sends $a_i$ to $a_{i+1}$ for $1 \leq i < n$.  These curves are not quite linearly independent in $H_1(S;\Z)$: their sum is the boundary of $P$, so we have a relation
\[  a_n = -a_1 - a_2 - \dots - a_{n-1}, \]
but the curves $a_1,\dots,a_{n-1}$ are linearly independent, and their span is Lagrangian in $H_1(S;\Z) \cong \Z^{2(n-1)}$ with respect to the intersection form.  We extend these curves to an integral basis
\[ a_1,\dots,a_{n-1},\ b_1,\dots,b_{n-1} \]
of $H_1(S;\Z)$ as shown in Figure~\ref{fig:cable-fiber}, where each intersection $b_i \cap P$ is a properly embedded arc in $P$ from a point on $a_i$ to a point on $a_{i+1}$.

In the given basis, the monodromy $\phi : S \to S$ of $\tilde{K}_{1,n}$ acts on $H_1(S;\Z)$ with block form 
\[ \phi_* = \begin{pmatrix} A & * \\ 0 & B \end{pmatrix}, \]
where $A$ and $B$ are $(n-1) \times (n-1)$ matrices and
\[ A = \begin{pmatrix}
0 & 0 & 0 & \dots & 0 & -1 \\
1 & 0 & 0 & \dots & 0 & -1 \\
0 & 1 & 0 & \dots & 0 & -1 \\
\vdots & \vdots & \vdots & \ddots & \vdots & . \\
0 & 0 & 0 & \dots & 0 & -1 \\
0 & 0 & 0 & \dots & 1 & -1
\end{pmatrix}. \]
To work out the diagonal entries of the matrix $B$, we observe that for $1 \leq i < n-1$, the curve $\phi(b_i)$ that meets $P$ in an arc from some point on $\phi(a_i) = a_{i+1}$ to another point on $\phi(a_{i+1}) = a_{i+2}$.  This means that the difference in intersection forms
\[ \langle \phi(b_i), \cdot\rangle - \langle b_{i+1}, \cdot\rangle \]
is zero on $\Span(a_j)$, so it must belong to their orthogonal complement, which is again $\Span(a_j)$.  It follows that the $b_i$-component of $\phi_*(b_i) \in H_1(S;\Z)$ is zero for $i=1,\dots,n-2$.  For $b_{n-1}$, the same argument says that 
\[ \phi_*(b_{n-1}) + \sum_{j=1}^{n-1} b_j \in \Span(a_1,\dots,a_{n-1}), \]
so in particular the $b_{n-1}$-component of $\phi_*(b_{n-1})$ is $-1$.  We conclude that $\tr(A) = \tr(B) = -1$, and hence that
\[ \tr(\phi_*) = \tr(A) + \tr(B) = -2. \qedhere \]
\end{proof}

\subsection{Knot Floer homology of cables of dual knots} \label{ssec:hfk-cable}

Let the knot $K \subset S^1 \times S^2$ be an $n$-stranded spherical braid closure with a longitudinal L-space surgery $Y$, and form the cable
\[ \tilde{K}_{1,n} \subset Y \]
of the dual knot in that L-space, exactly as in Definition~\ref{def:dual-cable}.  We observe that $\tilde{K}_{1,n}$ is an L-space knot, in the following sense.

\begin{lemma} \label{lem:cable-Lspace}
The cabled knot $\tilde{K}_{1,n} \subset Y$ has infinitely many L-space surgeries.
\end{lemma}

\begin{proof}
Let $\gamma \subset \partial E_{\tilde{K}_{1,n}}$ be any slope at distance $1$ from the cabling slope.  Then we know from \cite[Lemma~7.2]{gordon} that $\gamma$-surgery on the cabling slope inside the solid torus $N(\tilde{K})$ produces another solid torus $S^1 \times D^2$, so $\gamma$-surgery on $\tilde{K}_{1,n}$ itself produces the same result as some Dehn surgery on $\tilde{K}$, or equivalently as some Dehn surgery on $K$.  There are infinitely many such slopes $\gamma$, and at most one of them is the rational longitude of $\tilde{K}_{1,n}$, so all but at most one of these surgeries yields the same 3-manifold as some non-meridional surgery on $K$.  Proposition~\ref{prop:spherical-braid} says that all such surgeries on $K$ are L-spaces, so the corresponding surgeries on $\tilde{K}_{1,n}$ are L-spaces as well.
\end{proof}

Our main goal in this subsection is to use Lemma~\ref{lem:cable-Lspace} to determine some of the knot Floer homology of $\tilde{K}_{1,n}$.  We recall from \S\ref{ssec:fibered-cable} that $\tilde{K}_{1,n}$ has Seifert genus $n-1$, so that $1-g(\tilde{K}_{1,n}) = 2-n$.

\begin{proposition} \label{prop:hfk-2-n}
Let $K \subset S^1\times S^2$ be an $n$-stranded spherical braid closure with a longitudinal L-space surgery $Y$, and form the cable $\tilde{K}_{1,n} \subset Y$ of the dual knot as in Definition~\ref{def:dual-cable}.  Then
\[ \hfkhat(Y,\tilde{K}_{1,n}, 1-g(\tilde{K}_{1,n})) \cong \F_0^3 \oplus \F_1, \]
where the subscripts denote the mod $2$ Maslov grading.
\end{proposition}

In order to prove Proposition~\ref{prop:hfk-2-n} we must first recall some background, following \cite[\S2.2]{rasmussen-rasmussen} or \cite[\S2.1]{greene-lewallen-vafaee}.  Writing $E_J = Y \setminus N(J)$ for the exterior of a knot $J \subset Y$ and $\mu \subset \partial E_J$ for its meridian, the relative $\spc$ structures
\[ \spc(E_J,\partial E_J) \]
form a torsor over $H_1(E_J)$, and we write
\[ \spc(J) \]
for the set of $[\mu]$-orbits, which comes with isomorphisms $i_v,i_h : \spc(J) \to \spc(Y)$.  Then the knot Floer homology
\[ \hfkhat(Y,J) = \bigoplus_{\spinc \in \spc(J)} \hfkhat(Y,J,\spinc) \]
carries integer-valued Alexander and Maslov gradings, as well as a pair of differentials $\tilde{d}_h$ and $\tilde{d}_v$ on each $\hfkhat(Y,J,\spinc)$ whose homologies are $\hfhat(Y,i_h(\spinc))$ and $\hfhat(Y,i_v(\spinc))$ respectively.  These differentials both change the parity of the Maslov grading, and $\tilde{d}_v$ raises the Alexander grading while $\tilde{d}_h$ lowers it.

Now Lemma~\ref{lem:cable-Lspace} says that $\tilde{K}_{1,n}$ is a knot in an L-space with a nontrivial L-space surgery, so a result of Rasmussen and Rasmussen \cite[Lemma~3.2]{rasmussen-rasmussen} says that the knot Floer homology
\[ \hfkhat(Y,\tilde{K}_{1,n}) \]
consists of \emph{coherent chains}.  Up to replacing the pair $(Y,\tilde{K}_{1,n})$ with the mirror $(-Y,-\tilde{K}_{1,n})$, we can assume that it consists specifically of \emph{positive} chains.  (This does not affect the value of $\hfkhat$ as long as we only take the Maslov grading modulo $2$, by \cite[Propositions~3.7--3.8]{osz-knot}.)  As detailed in \cite[\S2.1]{greene-lewallen-vafaee}, this means that each $\spc$ summand
\[ \hfkhat(Y, \tilde{K}_{1,n}, \spinc), \qquad \spinc \in \spc(\tilde{K}_{1,n}) \]
is generated by elements $x_1,\dots,x_k$ and $y_1,\dots,y_{k-1}$, all of which are homogeneous with respect to the Alexander--Maslov bigrading $(a,m)$, such that
\begin{align*}
\tilde{d}_v(y_i) &= x_{i+1}, & 1 &\leq i \leq k-1 \\
\tilde{d}_h(y_i) &= x_i, & 1 &\leq i \leq k-1 \\
\tilde{d}_v(x_i) = \tilde{d}_h(x_i) &= 0, & 1 &\leq i \leq k.
\end{align*}
This leads to a chain of strict inequalities
\begin{equation} \label{eq:alexander-increasing}
a(x_1) < a(y_1) < a(x_2) < a(y_2) < \dots < a(x_{k-1}) < a(y_{k-1}) < a(x_k),
\end{equation}
so $\hfkhat(Y,\tilde{K}_{1,n},\spinc)$ has rank $0$ or $1$ in every Alexander grading.  Rasmussen and Rasmussen \cite[\S3.1]{rasmussen-rasmussen} also observe that the $x_i$ all have even Maslov grading, while the $y_i$ have odd Maslov grading.  We will write
\[ a_{\min}(\spinc) = a(x_1) \]
for the lowest Alexander grading among the generators of $\hfkhat(Y,\tilde{K}_{1,n},\spinc)$, so that
\[ \hfkhat(Y,\tilde{K}_{1,n},\spinc, a_{\min}(\spinc)) \cong \F_0 \]
where the subscript again denotes the mod 2 Maslov grading.  Similarly, the generator in the next-lowest supported Alexander grading has odd Maslov grading.

Since $\tilde{K}_{1,n}$ is not only nullhomologous but fibered, of genus $g(\tilde{K}_{1,n}) = n-1$, we know by \cite[Theorem~1.1]{osz-contact} that
\[ \hfkhat(Y, \tilde{K}_{1,n}, 1-n) \cong \F, \]
and that $\hfkhat(Y,\tilde{K}_{1,n},a) = 0$ for all $a < 1-n$.  There must then be a unique $\spinc_0 \in \spc(\tilde{K}_{1,n})$ with $a_{\min}(\spinc_0) = 1 - n$ and $a_{\min}(\spinc) > 1 - n$ for all $\spinc \neq \spinc_0$: in other words, we have
\begin{equation} \label{eq:hfk-1-n}
\hfkhat(Y,\tilde{K}_{1,n}, 1-n) = \hfkhat(Y,\tilde{K}_{1,n},\spinc_0, 1-n) \cong \F_0,
\end{equation}
and similarly
\begin{equation} \label{eq:hfk-2-n}
\hfkhat(Y,\tilde{K}_{1,n}, 2-n) = \hfkhat(Y,\tilde{K}_{1,n},\spinc_0, 2-n) \oplus \left( \bigoplus_{a_{\min}(\spinc) = 2-n} \F_0 \right).
\end{equation}

\begin{lemma} \label{lem:bvv-revisited}
We have $\rank \hfkhat(Y, \tilde{K}_{1,n}, \spinc_0, 2-n) \geq 1$.
\end{lemma}

\begin{proof}
The main result of \cite{baldwin-velavick} tells us that
\[ \hfkhat(Y, \tilde{K}_{1,n}, \spinc_0, 2-n) \neq 0. \]
This is not quite the statement of \cite[Theorem~1.1]{baldwin-velavick}, which says only that \[ \hfkhat(Y,\tilde{K}_{1,n}, 2-n) \neq 0 \] without isolating the $\spc$ structure.  However, that proof proceeds by showing that (up to possibly mirroring $(Y,\tilde{K}_{1,n})$) there is a differential on $\hfkhat(Y,\tilde{K}_{1,n})$ whose component
\[ \partial: \hfkhat(Y,\tilde{K}_{1,n}, 2-n) \to \hfkhat(Y,\tilde{K}_{1,n},1-n) \cong \F \]
is nonzero, and this is only possible if some element of the domain with nonzero image is in the same $\spc$ structure as that image, which is necessarily $\spinc_0$.
\end{proof}

\begin{proof}[Proof of Proposition~\ref{prop:hfk-2-n}]
Take $\spinc_0 \in \spc(\tilde{K}_{1,n})$ as above.  Revisiting \eqref{eq:alexander-increasing}, if \[ \hfkhat(Y,\tilde{K}_{1,n}, \spinc_0,1-n) \] is generated by the element $x_1$, then the group
\[ \hfkhat(Y,\tilde{K}_{1,n},\spinc_0,2-n) \]
(which is nonzero by Lemma~\ref{lem:bvv-revisited}) must be generated by the corresponding $y_1$, which is in odd Maslov grading.  Thus \eqref{eq:hfk-2-n} becomes
\begin{equation} \label{eq:hfk-2-n-again}
\hfkhat(Y,\tilde{K}_{1,n}, 2-n) \cong \F_1 \oplus \F_0^{\#\{\spinc \mid a_{\min}(\spinc) = 2-n\}},
\end{equation}
and in combination with \eqref{eq:hfk-1-n} we have
\begin{align}
\chi\big(\hfkhat(Y,\tilde{K}_{1,n},1-n)\big) &= 1, \label{eq:chi-1-n} \\
\chi\big(\hfkhat(Y,\tilde{K}_{1,n},2-n)\big) &= \dim \hfkhat(Y,\tilde{K}_{1,n},2-n) - 2. \label{eq:chi-2-n}
\end{align}

We recall from \cite[Proposition~3.1]{rasmussen-lens} the relation
\[ \sum_a \chi(\hfkhat(Y,\tilde{K}_{1,n}, a))\cdot t^a = \pm t^k \cdot \Delta_{\tilde{K}_{1,n}}(t) \]
for some sign and some $k \in \Z$.  By Lemma~\ref{lem:cable-alexander} and the symmetry of the Alexander polynomial, the lowest-order terms on the right are $\dots + 2t^{2-n} + t^{1-n}$.  But then the $t^{1-n}$-coefficient precisely matches the Euler characteristic in \eqref{eq:chi-1-n}, so comparing the $t^{2-n}$ terms and applying \eqref{eq:chi-2-n} yields
\[ 2 = \dim \hfkhat(Y,\tilde{K}_{1,n},2-n) - 2. \]
We combine this with \eqref{eq:hfk-2-n-again} to conclude.
\end{proof}

\section{Fixed points of spherical braids} \label{sec:fixed}

Let $K \subset S^1 \times S^2$ be an $n$-stranded spherical braid closure, with longitudinal L-space surgery $Y$, and again write $\tilde{K} \subset Y$ for the surgery dual and
\[ \tilde{K}_{1,n} \subset Y \]
for the nullhomologous cable specified in Definition~\ref{def:dual-cable}.  Let $S = P \cup S_0$ be the fiber surface of $\tilde{K}_{1,n}$, as shown in Figure~\ref{fig:cable-fiber}, with monodromy $\phi$ that agrees with the braid action on the planar component $P$ and is periodic on $S_0$. Our goal here is to use the relationship between $\hfk(\tilde{K}_{1,n})$ and the symplectic Floer homology of $\phi : S \to S$, as developed by Lee--Taubes \cite{lee-taubes} and Ni \cite{ni-fixed} or Ghiggini--Spano \cite{ghiggini-spano}, to understand the fixed points of the braid action on $P$.

For any $n \geq 1$, the $n$-stranded spherical braid group $B_n(S^2)$ fits into a short exact sequence
\[ 1 \to \underbrace{\pi_1(\mathrm{Homeo}^+(S^2))}_{\cong \Z/2\Z} \to B_n(S^2) \to \operatorname{Mod}(S_{0,n}) \to 1, \]
with the kernel of the surjection generated by a full twist $\Delta^2 = (\sigma_1\dots\sigma_{n-1})^n$ on all $n$ strands, as described in \cite[\S9.1.4]{farb-margalit}.  In the sequel, we will identify a spherical braid with the corresponding mapping class in order to talk about its Nielsen--Thurston class.

We begin with a few lemmas about curves and subsurfaces of $S^2$ fixed by a spherical braid.  These will be useful in restricting the possible types of regions that can occur in the Nielsen--Thurston form of the corresponding action on a punctured $S^2$.

\begin{lemma} \label{lem:inessential-fixed-oriented-curve}
Let $\beta$ be a spherical braid on $n \geq 2$ strands with connected closure $K \subset S^1\times S^2$.  If the action
\[ \beta : (S^2, n) \to (S^2,n) \]
restricts to an orientation-preserving homeomorphism on some simple closed curve $c$ that is disjoint from the punctures, then $c$ bounds a disk $D^2 \subset S^2$ that is also disjoint from the punctures.
\end{lemma}

\begin{proof}
Fix orientations on $S^2$ and on $c$.  Then $c$ divides $S^2$ into a pair of disks $D$ and $D'$, which we orient as submanifolds of $S^2$; the curve $c$ is the oriented boundary of exactly one of them, say $D$ without loss of generality.  The action of $\beta$ on $S^2$ either fixes $D$ and $D'$ setwise or exchanges them; but $\beta(D)$ has oriented boundary $\beta(c)$, which is the same oriented curve as $c$ itself, so we must have $\beta(D) = D$ and $\beta(D) = D'$.

The action of $\beta$ preserves the subset of punctures lying in $D$, since it fixes $D$ setwise, and likewise $\beta$ preserves the subset of punctures lying in $D'$.  But since $K$ is connected we know that it acts transitively on the set of all $n$ punctures, so either all of the punctures lie in $D$ or all of them lie in $D'$.  In these cases either $D'$ or $D$ is the desired puncture-free disk, respectively.
\end{proof}

\begin{lemma} \label{lem:no-fixed-components}
Let $\beta$ be a spherical braid on $n \geq 2$ strands with connected closure $K \subset S^1\times S^2$, and suppose that the action
\[ \beta : (S^2, n) \to (S^2, n) \]
acts as the identity on some compact, connected subsurface $F \subset S^2$ disjoint from the punctures.  Then at least one component of $S^2 \setminus F$ is a disk with no punctures.
\end{lemma}

\begin{proof}
Since $\beta$ fixes $F$ pointwise, it preserves the orientation of each component of $\partial F$.  Fixing a component $c$, Lemma~\ref{lem:inessential-fixed-oriented-curve} says that $c$ bounds a disk $D \subset S^2$ with no punctures.  If the interior of $D$ is disjoint from $F$, then $D$ is the desired surface.  Otherwise $D$ contains $F$, so we take an innermost boundary component $c' \subset \partial F$ inside of $D$ and use the disk bounded by $c'$ inside $D$.
\end{proof}

Given a map $\psi: \Sigma \to \Sigma$, we now recall the computation of its symplectic Floer homology $\hfsymp(\Sigma, \psi)$ in terms of its Nielsen--Thurston decomposition, as stated in \cite[Theorem~4.16]{cotton-clay} or \cite[Theorem~1.3]{ni-fixed}.  From here on we will take $\hfsymp$ to have coefficients in $\F = \Z/2\Z$, just as with $\hfkhat$.

Following \cite[\S4.2]{cotton-clay} or \cite[\S3]{ni-fixed}, we can isotope $\psi$ into a standard form which is convenient for relating $\hfsymp(\Sigma,\psi)$ to the fixed points of $\psi$.  This standard form comes equipped with a $\psi$-invariant union of finitely many closed, essential annuli $N \subset \Sigma$, such that for each component $C$ of $\Sigma \setminus \inr(N)$, there is an integer $\ell \geq 1$ such that $\psi^\ell(C) = C$ and the restriction $\psi^\ell|_C$ is either periodic or pseudo-Anosov.  Each annular component $A \subset N$ satisfies $\psi^\ell(A) = A$ for some $\ell \geq 1$, and we say that $\psi^\ell|_A$ is either
\begin{enumerate}
\item a \emph{twist map} if $A$ has coordinates $(q,p) \in [0,1] \times S^1$ such that $\psi^\ell(q,p) = (q,p-f(q))$, 
\item or a \emph{flip-twist map} if $A$ has such coordinates with $\psi^\ell(q,p) = (1-q,-p+f(q))$
\end{enumerate}
for some smooth, strictly monotone $f : [0,1] \to \R$.  If $\psi$ itself fixes $A$ setwise, then either $\psi|_A$ is a twist map and we require it to have no fixed points on the interior of $A$ (see \cite{cotton-clay, ni-fixed} for more details), or $\psi|_A$ is a flip-twist map and it has two fixed points.

Now suppose for simplicity that the above standard form has no fixed components, meaning components $C$ such that $\psi|_C = \mathrm{id}_C$.  Then according to \cite[Lemma~4.15]{cotton-clay}, the chain complex computing $\hfsymp(\Sigma,\psi)$ splits along components of this decomposition, and hence its homology also splits into a direct sum of the form
\begin{equation} \label{eq:hfsymp-nielsen-thurston}
\hfsymp(\Sigma, \psi) \cong \F^{2n_f} \oplus \bigoplus_{\substack{C \subset \Sigma \setminus \inr(N) \\ \psi(C)=C}} \hfsymp(C,\psi|_C).
\end{equation}
Here the exponent $n_f$ is counts the number of flip-twist annuli $A \subset N$ that are fixed setwise by $\psi$.  Following Gautschi \cite{gautschi}, periodic components $C$ contribute
\begin{equation} \label{eq:hfsymp-periodic}
\hfsymp(C, \psi|_C) \cong \F^{\Lambda(\psi|_C)}
\end{equation}
to this formula, where $\Lambda$ denotes the Lefschetz number.

\begin{remark}
This discussion is slightly simplified from \cite{cotton-clay} because we have disallowed the existence of fixed components, which can interact nontrivially with pseudo-Anosov components.  See also \cite[\S3]{ni-fixed} for an explanation of why the $\F^{2n_f}$ summand is explicitly included in \cite[Theorem~1.3]{ni-fixed} but not in \cite[Theorem~4.16]{cotton-clay}.
\end{remark}

\begin{proposition} \label{prop:hfsymp-braid}
Let $\beta$ be a spherical braid on $n \geq 2$ strands, whose closure is an L-space knot $K \subset S^1\times S^2$.  Let
\[ P = (\{\pt\} \times S^2) \setminus N(K) \]
be a planar rational Seifert surface for $K$, so that $\beta$ acts on $P$.  Then
\[ \dim \hfsymp(P,\beta) = 2. \]
\end{proposition}

\begin{proof}
This follows from the proof of \cite[Theorem~1.2]{ni-fixed}, exactly as in \cite[Proposition~2.9]{bs-traces}.  Let $S = P \cup S_0$ be the fiber surface of $\tilde{K}_{1,n}$ and $\phi$ its monodromy, as described above.  Ni constructs a closed surface
\[ \Sigma = S \cup S' \]
and extends $\phi$ to a map $\psi: \Sigma \to \Sigma$ such that $\psi|_{S'}$ is the monodromy of some cable knot in $S^1\times S^2$ and has no fixed points.  The mapping class of $\psi$ is reducible, since it fixes the boundary of $S_0$ setwise: more precisely, it fixes both the multicurve $\partial P \subset \inr(S)$ and the single curve $\partial S$, and the union of these is $\partial S_0$.

Under the assumption (introduced in \cite[Proposition~4.3]{ni-fixed}) that $\phi$ is not left-veering, which applies in our situation because $\tilde{K}_{1,n}$ is a positive cable, Ni proves that
\[ \dim \hfsymp(\Sigma,\psi) = \dim \hfkhat(Y, \tilde{K}_{1,n}, g(\tilde{K}_{1,n})-1) - 1. \]
We apply a standard symmetry of knot Floer homology \cite[Proposition~3.10]{osz-knot} to show that this is equal to
\[ \dim \hfkhat(Y, \tilde{K}_{1,n}, 1-g(\tilde{K}_{1,n})) - 1 = 3 \]
by Proposition~\ref{prop:hfk-2-n}.

We now isotope $\psi$ into a standard form as described above.  We can take the union $N$ of annuli to contain a closed tubular neighborhood of $\partial S_0$, together with a possibly empty collection of disjoint essential annuli in $P$.  Then the components of $\Sigma \setminus \inr(N)$ will be the setwise-fixed periodic regions $S_0$ and $S'$, together with the Nielsen--Thurston components of $\beta = \psi|_P$, whatever they may be.  We observe that the action of $\psi$ on $\Sigma \setminus \inr(N)$ has no pointwise-fixed components: we already know that it acts nontrivially on both $S_0$ and $S'$, while Lemma~\ref{lem:no-fixed-components} says that it can't fix any components in $P$.  We also note that any flip-twist annuli $A \subset N$ fixed setwise by $\psi$ must lie in the interior of $P$, because among the components of $\partial S_0$, only the curve $\partial S$ is fixed by $\psi$ and this corresponds to a twist annulus.

Combining the above computation of $\hfsymp(\Sigma,\psi)$ with \eqref{eq:hfsymp-nielsen-thurston}, we now have
\begin{equation} \label{eq:hfsymp-sigma}
\F^3 \cong \hfsymp(\Sigma,\psi) \cong \hfsymp(P, \beta) \oplus \hfsymp(S_0,\psi|_{S_0}) \oplus \dim \hfsymp(S', \psi|_{S'}).
\end{equation}
The restriction of $\psi$ to $S'$ (denoted $\hat\sigma|_{\bar{E}}$ in \cite[\S4]{ni-fixed}) has no fixed points, so
\begin{equation} \label{eq:hfsymp-s'}
\hfsymp(S', \psi|_{S'}) = 0.
\end{equation}
We also claim that $\Lambda(\psi|_{S_0}) = 1$, which by \eqref{eq:hfsymp-periodic} will mean that
\begin{equation} \label{eq:hfsymp-s0}
\hfsymp(S_0, \psi|_{S_0}) \cong \F.
\end{equation}

To prove this claim, we note that the planar surface $S_0$ has $n+1$ boundary components, of which $n$ are the $\psi$-orbit $\partial P$.  These $n$ components give an integral basis of $H_1(S_0;\Z)$, and $\psi$ acts as the identity (in particular, with trace $1$) on $H_0(S_0;\Z) \cong \Z$, so the Lefschetz number of $\psi|_{S_0}$ is
\begin{align*}
\Lambda(\psi|_{S_0}) &= 1 - \tr\big(\phi_*: H_1(S_0;\Z) \to H_1(S_0;\Z)\big) \\
&= 1 - \tr \begin{pmatrix}
0 & 0 & \dots & 0 & 1 \\
1 & 0 & \dots & 0 & 0 \\
0 & 1 & \dots & 0 & 0 \\
\vdots & \vdots & \ddots & \vdots & \vdots \\
0 & 0 & \dots & 1 & 0
\end{pmatrix} = 1
\end{align*}
after all.   This establishes \eqref{eq:hfsymp-s0}, which we combine with \eqref{eq:hfsymp-sigma} and \eqref{eq:hfsymp-s'} to complete the proof.
\end{proof}

We now turn to the computation of $\hfsymp(P,\beta)$.  The next several lemmas will use a common set of hypotheses, which we state here for convenience.

\begin{setup} \label{setup:nt-component}
Let $\beta$ be a spherical braid on $n \geq 2$ strands with connected closure $K \subset S^1\times S^2$, and let $P$ be a planar rational Seifert surface for $K$.  Let $C \subset P \setminus \inr(N)$ be a connected component of the Nielsen--Thurston decomposition of $\beta : P \to P$, and suppose that $\beta(C) = C$.  
\end{setup}

\begin{lemma} \label{lem:beta-moves-boundary}
Assume Setup~\ref{setup:nt-component}.  Then every boundary component $c \subset \partial C$ satisfies $\beta(c) \neq c$.
\end{lemma}

\begin{proof}
Fix a component $c \in \partial C$.  If $c \subset \partial P$ then $c$ is the meridian of some puncture of $(S^2,n)$, and since $K$ is connected, the $\beta$-action cannot fix this puncture; then $c$ is sent to the meridian of another puncture, so $\beta(c) \neq c$ as claimed.

In the remaining cases $c$ lies on the interior of $P$, where it is separating since $P$ is planar.  We thus have $C$ on one side of $c$ and $P \setminus C$ on the other.  Now $\beta$ is orientation-preserving and fixes $C$ setwise, so if it fixes $c$ setwise then it also fixes the boundary orientation inherited by $c$ as a component of $\partial C$.  But this contradicts Lemma~\ref{lem:inessential-fixed-oriented-curve}, since $c$ is essential in $(S^2,n)$, so $\beta$ cannot fix $c$ after all.
\end{proof}

\begin{lemma} \label{lem:beta-component-lefschetz}
Assume Setup~\ref{setup:nt-component}.  Then the restriction $\beta|_C : C \to C$ has Lefschetz number $\Lambda(\beta|_C) = 2$.
\end{lemma}

\begin{proof}
Just as in our computation of $\Lambda(\psi|_{S_0})$ in the proof of Proposition~\ref{prop:hfsymp-braid}, we can write
\[ \Lambda(\beta|_C) = 1 - \tr\big( (\beta|_C)_*: H_1(C;\Z) \to H_1(C;\Z) \big). \]
Let $c_1,\dots,c_n$ be the components of $\partial C$, equipped with the boundary orientation inherited from $C$.  Then $C$ is planar, as a subsurface of $P$, so the classes $[c_i]$ span $H_1(C;\Z)$ with the single relation
\[ \sum_{i=1}^n [c_i] = 0. \]
This means that $[c_1],[c_2],\dots,[c_{n-1}]$ is an integral basis of $H_1(C;\Z)$.

Lemma~\ref{lem:beta-moves-boundary} says that $\beta(c_i) \neq c_i$ for all $i \leq n$.  In particular there is a permutation $\sigma$ of $1,\dots,n$ with no fixed points that satisfies
\[ (\beta|_C)_*[c_i] = [c_{\sigma(i)}] \]
for all $i$; we note that the coefficient on the right is $+1$ rather than $-1$, because $\beta$ preserves the orientation of $P$ and hence of $C$, and this means that it preserves the boundary orientation on the components of $\partial C$.  We assume without loss of generality that the $c_i$ are labeled so that $\beta(c_{n-1}) = c_n$, whence
\[ (\beta|_C)_*[c_{n-1}] = [c_n] = -[c_1] - [c_2] - \dots - [c_{n-1}]. \]
In our chosen basis of $H_1(C;\Z)$, the endomorphism $(\beta|_C)_*$ is represented by an $(n-1)\times(n-1)$ matrix whose $(n-1)$st diagonal entry is then equal to $-1$.  For all $j < n-1$, by contrast, the $j$th diagonal entry is $0$, since $(\beta|_C)_*[c_j] = [c_{\sigma(j)}]$ where $\sigma(j) < n-1$ is not equal to $j$.  It follows that
\[ \tr\big( (\beta|_C)_*: H_1(C;\Z) \to H_1(C;\Z) \big) = \underbrace{0 + 0 + \dots + 0}_{n-2} + (-1) = -1, \]
so the Lefschetz number is indeed $1 - (-1) = 2$ as claimed.
\end{proof}

\begin{lemma} \label{lem:hfsymp-pA-component}
Assume Setup~\ref{setup:nt-component}.  If the restriction $\beta|_C$ is pseudo-Anosov, with invariant foliations $\cF^C_*$, then
\[ \dim \hfsymp(C, \beta|_C) = \#\Fix(\beta|_C), \]
and $\beta$ rotates the singular prongs of $\cF^C_*$ nontrivially at any singular point fixed by $\beta$.
\end{lemma}

\begin{proof}
Proposition~\ref{prop:hfsymp-braid} says that $\hfsymp(P, \beta) \cong \F^2$, and $\hfsymp(C,\beta|_C)$ is a direct summand of this by \eqref{eq:hfsymp-nielsen-thurston}, so
\[ \dim \hfsymp(C,\beta|_C) \leq 2. \]
This summand was computed by Cotton-Clay \cite[Theorem~3.6]{cotton-clay}, who showed that the $\beta$-action can be perturbed to a standard form $\phi_{sm} : C \to C$ for which the differential on $\cfsymp(C,\phi_{sm})$ vanishes identically: in other words, so that $\phi_{sm}$ has exactly $\dim \hfsymp(C,\beta|_C)$ fixed points.  This perturbation is described in \cite[\S3.2]{cotton-clay}, where it is supported on a neighborhood of the singular points of $\cF^C_*$.  Cotton-Clay shows that its fixed points are determined by the fixed points $x$ of $\beta|_C$ as follows:
\begin{enumerate}
\item If $x$ is a regular point of $\cF^C_*$, then it remains fixed by $\phi_{sm}$.
\item If $x$ is a singular point of $\cF^C_*$ that is rotated nontrivially by $\beta|_C$, then it produces a single elliptic fixed point of $\phi_{sm}$.
\item If $x$ is a $p$-pronged, unrotated singular point of $\cF^C_*$, then it contributes $p-1$ positive hyperbolic fixed points to $\phi_{sm}$.
\end{enumerate}
There are no contributions from boundary prongs, because Lemma~\ref{lem:beta-moves-boundary} says that no component of $\partial C$ is fixed by $\beta$, and so these components do not produce fixed points of the perturbation $\phi_{sm}$.

The upshot of the above discussion is that there are at most two fixed points of $\phi_{sm}$, and these must come from an equal number of fixed points of $\beta$, with one possible exception to be ruled out.  The exceptional case is that $\beta|_C$ could have exactly one fixed point, which is a 3-pronged unrotated singular point of $\cF^C_*$, and then $\phi_{sm}$ would have exactly two positive hyperbolic fixed points.  Positive hyperbolic fixed points have Lefschetz index $-1$, and this means that
\[ \Lambda(\beta|_C) = \Lambda(\phi_{sm}) = (-1) + (-1) = -2, \]
contradicting Lemma~\ref{lem:beta-component-lefschetz}.  Thus the exceptional case cannot occur after all.
\end{proof}

\begin{theorem} \label{thm:hfsymp-computation}
Let $\beta$ be a spherical braid on $n \geq 2$ strands, whose closure is an L-space knot $K \subset S^1\times S^2$, and let
\[ P = (\{\pt\} \times S^2) \setminus N(K) \]
be a planar rational Seifert surface for $K$.  Suppose that the Nielsen--Thurston decomposition of $\beta: P \to P$ has
\begin{itemize}
\item $n_f$ flip-twist annuli, 
\item $n_p$ periodic components $C \subset P \setminus \inr(N)$ that are fixed setwise by $\beta$;
\item and a total of $n_h$ fixed points among the pseudo-Anosov components of $P \setminus \inr(N)$.
\end{itemize}
Then $2n_f + 2n_p + n_h = 2$, and in standard form the map $\beta$ has exactly two fixed points.
\end{theorem}

\begin{proof}
Combining Proposition~\ref{prop:hfsymp-braid} and \eqref{eq:hfsymp-nielsen-thurston}, as applied to the Nielsen--Thurston decomposition of the braid action $\beta : P \to P$, gives
\[ \F^{2n_f} \oplus \bigoplus_{\substack{C \subset \Sigma \setminus \inr(N) \\ \beta(C)=C}} \hfsymp(C,\beta|_C) \cong \F^2. \]
Each periodic component $C$ fixed setwise by $\beta$ contributes $\F^2$ to the sum on the left side, by \eqref{eq:hfsymp-periodic} and Lemma~\ref{lem:beta-component-lefschetz}, for a total contribution of $\F^{2n_p}$ across all periodic components.  Similarly, the pseudo-Anosov components each contribute $\F^{\#\Fix(C)}$ by Lemma~\ref{lem:hfsymp-pA-component}, for a total of $\F^{n_h}$.  The relation $2n_f + 2n_p + n_h = 2$ now follows by comparing the dimensions of each side.

We now count fixed points of $\beta$ as follows.  It has exactly $2n_f$ fixed points on the collection of annuli $N$, because it has no fixed points on any twist annulus (though Lemma~\ref{lem:inessential-fixed-oriented-curve} says that $\beta$ cannot fix any such annuli anyway) and two fixed points on each flip-twist annulus.  A fixed point in a periodic or pseudo-Anosov component must belong to a setwise-fixed component $C$.  If $\beta|_C$ is periodic, then each fixed point is elliptic and so has Lefschetz index 1, as shown in \cite[Proposition~9]{gautschi} or \cite[Lemma~3.6]{jiang-guo}; but then the total number of fixed points in $C$ is $\Lambda(\beta|_C) = 2$ by Lemma~\ref{lem:beta-component-lefschetz}, and so the total number across all periodic regions is $2n_p$.  And then by definition $\beta$ has $n_h$ fixed points in the remaining regions, which are the pseudo-Anosov ones, so the total number of fixed points is $2n_f + 2n_p + n_h = 2$.
\end{proof}

The complement of the braid closure $K$ is the mapping torus of this action on the $n$-punctured sphere, so $K$ is hyperbolic precisely when the braid is pseudo-Anosov \cite{thurston-diffeomorphisms}.

\begin{theorem} \label{thm:two-fixed}
Let $\beta$ be a spherical braid with $n \geq 2$ strands, whose closure is a hyperbolic L-space knot in $S^1\times S^2$.  Up to isotopy, the induced action
\[ \beta: (S^2,n) \to (S^2,n) \]
is a pseudo-Anosov map with exactly two fixed points.  Moreover, the $\beta$-action rotates the singular prongs of the invariant foliations $\cF^\beta_*$ nontrivially at any singular point fixed by $\beta$.
\end{theorem}

\begin{proof}
The knot complement is the mapping torus of $\beta$-action on the $n$-punctured sphere, hence is hyperbolic precisely when $\beta$ is pseudo-Anosov \cite{thurston-diffeomorphisms}.  The fact that there are two fixed points is then Theorem~\ref{thm:hfsymp-computation}, in the case where $P$ consists entirely of a single pseudo-Anosov component, and the prongs at a singular point of $\cF^\beta_*$ are rotated nontrivially by Lemma~\ref{lem:hfsymp-pA-component}.
\end{proof}

\begin{proof}[Proof of Theorem~\ref{thm:two-fixed-main}]
We apply Theorem~\ref{thm:hfsymp-computation} in the case where $\phi$ is the standard Nielsen--Thurston form of $\beta$.  If $\beta$ is in a pseudo-Anosov mapping class then it follows that $\phi$ is the pseudo-Anosov map in that class, exactly as in Theorem~\ref{thm:two-fixed}.
\end{proof}

We conclude by observing that Theorem~\ref{thm:hfsymp-computation} is optimal, in the following sense.

\begin{proposition} \label{prop:two-optimal}
Let $\beta \in B_n(S^2)$ be a spherical braid with connected closure, where $n \geq 2$.  Then the action of $\beta$ on $(S^2, n)$ has at least two fixed points.
\end{proposition}

\begin{proof}
The $\beta$-action on $(S^2,n)$ permutes the punctures transitively since $\beta$ has connected closure, so this action extends across the punctures $q_1,\dots,q_n$ to an orientation-preserving homeomorphism $f: S^2 \to S^2$.  The punctures $q_i$ form a single orbit of order $n > 1$ under the action of $f$, since $\beta$ has connected closure.  We observe that the map $f$ has Lefschetz number $2$, since it acts as the identity on $H_*(S^2)$, and so it must fix some point $p \in S^2$, which is necessarily different from the $q_i$.

Suppose that $p$ is the unique fixed point of $\beta$, or equivalently of $f$.  Then stereographic projection
\[ \pi: S^2 \setminus \{p\} \xrightarrow{\cong} \R^2 \]
centered at $p$ turns $f$ into a continuous, orientation-preserving map
\[ g = \pi \circ f|_{S^2\setminus\{p\}} \circ \pi^{-1}: \R^2 \to \R^2 \]
with no fixed points.  Since $g$ has no fixed points, the Brouwer plane translation theorem \cite{brouwer-translation} says that it cannot have a periodic orbit either.  But at the same time we know that the $n$ points $\pi(q_i) \in \R^2$ do form a periodic orbit of $g$, since $g\big( \pi(q_i) \big) = \pi\big( f(q_i) \big)$, so this is a contradiction and we conclude that $\beta$ must have fixed at least one other point after all.
\end{proof}

\section{Spherical braids with two fixed points} \label{sec:two}

Let $K \subset S^1 \times S^2$ be the connected closure of a spherical $n$-braid $\beta$ for some $n \geq 1$, and suppose that $K$ is hyperbolic; then the braid $\beta$ is pseudo-Anosov, its action on $(S^2,n)$ permutes the $n$ marked points transitively, and $n \geq 4$ since all of the spherical braid groups on at most three strands are finite.  Let $(\cF^\beta_u,\mu^\beta_u)$ and $(\cF^\beta_s,\mu^\beta_s)$ be the invariant foliations of $\beta$.  

We form a branched double covering $\pi : \Sigma \to S^2$ as follows: if $n$ is even, we take the branch locus to be the set of $n$ marked points, while if $n$ is odd it consists of the $n$ marked points together with an additional $(n+1)$st point $q \in S^2$.  (We do this because we can only take branched double covers of $S^2$ when the intended branch locus has even cardinality.)  The surface $\Sigma$ has genus
\[ g(\Sigma) = \left\lfloor \frac{n-1}{2} \right\rfloor = \begin{cases} n/2 - 1, & n\text{ even} \\ (n-1)/2, & n\text{ odd}. \end{cases} \]
We lift $\beta$ to a pseudo-Anosov map
\[ \phi: \Sigma \to \Sigma, \]
with invariant foliations $(\cF_u,\mu_u)$ and $(\cF_s,\mu_s)$ that agree with $\pi^*\cF^\beta_u$ and $\pi^*\cF^\beta_s$ away from the preimages of the marked points.

\begin{lemma} \label{lem:one-prong}
If $\beta \in B_n(S^2)$ is pseudo-Anosov and has connected closure, then the invariant foliations of $\beta$ have exactly one prong at each marked point.
\end{lemma}

\begin{proof}
Since $\beta$ permutes the marked points transitively, the invariant foliations of $\beta$ have the same numbers $k \geq 1$ of prongs at each marked point.  We lift $\beta$ to $\phi$ on the branched double cover $\Sigma$ as described above, with invariant foliations $(\cF_u,\mu_u)$ and $(\cF_s,\mu_s)$; then each foliation $\cF_*$ must have exactly $2k \geq 2$ prongs at each of the $n$ preimages of the marked points.  We apply the Euler--Poincar\'e formula to $\cF_*$, counting the prongs at these preimages and discarding the prong counts at other singular points of $\cF_*$, to see that
\[ n(2k-2) \leq 4g(\Sigma) - 4 \leq 2n - 6, \]
or $(2k-4)n \leq - 6$, which is only possible if $k=1$.
\end{proof}

\begin{lemma} \label{lem:sum-prongs}
Let $\beta \in B_n(S^2)$ be pseudo-Anosov and have connected closure, and suppose that the $\beta$-invariant foliations $\cF^\beta_*$ have $k \geq 0$ singularities away from the marked points, with prong numbers
\[ a_1 \geq a_2 \geq \dots \geq a_k \geq 3. \]
Then $\sum_i (a_i-2) = n - 4$, and so $k \leq n-4$ with equality if and only if $a_i=3$ for all $i$.
\end{lemma}

\begin{proof}
Again we lift $\beta$ to a map $\phi: \Sigma \to \Sigma$ on the branched double cover.  If $n$ is even, then the invariant foliations $\cF_*$ on $\Sigma$ have $2k$ singularities which lie in pairs over the singularities of $\cF^\beta_*$, with prong numbers $a_1,a_1,a_2,a_2,\dots,a_k,a_k$.  (Lemma~\ref{lem:one-prong} guarantees that the preimages of the marked points are in fact smooth points of $\cF_*$.)  The Euler--Poincar\'e formula gives
\[ \sum_{i=1}^k 2(a_i-2) = 4g(\Sigma) - 4 = 2n-8, \]
or $\sum_i (a_i-2) = n - 4$.  The left side is at least $k$, so we see that $k \leq n-4$ with equality if and only if each summand $a_i-2$ is exactly $1$, i.e., if $a_i=3$ for all $i$.

Supposing instead that $n$ is odd, we can take the additional branch point $q$ to be disjoint from the singular points of the $\cF^\beta_*$, and then we have the same pairs of singularities as before and an additional 4-pronged singularity at $\pi^{-1}(q)$.  Now the Euler--Poincar\'e formula reads
\[ (4-2) + \sum_{i=1}^k 2(a_i-2) = 4g(\Sigma) - 4 = 2n - 6, \]
so again $\sum_i (a_i-2) = n - 4$.
\end{proof}

\subsection{4-braids}

In this subsection we prove that there are no hyperbolic L-space knots $S^1\times S^2$ of order 4.

\begin{proposition} \label{prop:4-fpf}
Let $\beta$ be a pseudo-Anosov spherical 4-braid with connected closure.  Then the map $(S^2,4) \to (S^2,4)$ induced by $\beta$ has at least four fixed points.
\end{proposition}

\begin{proof}
Let $\pi: T^2 \to S^2$ be the double cover branched over the four marked points, with covering involution $\iota: T^2 \to T^2$, and lift $\beta$ to $\phi: T^2 \to T^2$ as described above.  Lemma~\ref{lem:sum-prongs} says that the $\beta$-invariant foliations $\cF^\beta_*$ are nonsingular away from the marked points, so $\phi$ is in fact Anosov, with nonsingular invariant foliations $\cF_*$.  In particular, the induced map
\[ \phi_*: H_1(T^2;\Z) \to H_1(T^2;\Z) \]
satisfies $|\tr(\phi_*)| > 2$.  We observe as a consequence of the Lefschetz fixed point theorem that $\phi$ must have fixed points, as must any Anosov map of the torus, because otherwise the Lefschetz number $\Lambda(\phi) = 2 - \tr(\phi_*)$ would be zero, and this is not the case.

Now we consider a point $p \in S^2$ fixed by the action of $\beta$, as guaranteed by Proposition~\ref{prop:two-optimal}.  Then $p$ must necessarily be different from the marked points, so $\pi^{-1}(p)$ consists of two points exchanged by $\iota$, and $\phi$ must either fix them both or exchange them.  Moreover, if $x$ is any fixed point of $\phi$ then
\[ \pi(x) = \pi\big( \phi(x) \big) = \beta\big( \pi(x) \big), \]
so $x$ lies over a fixed point of $\beta$.

Suppose now that $\beta$ fixes at most three points $p_1,\dots,p_k \in S^2$.  Each preimage $\pi^{-1}(p_i)$ contributes either $0$ or $2$ to the count of fixed points of $\phi$, depending on whether $\phi$ exchanges them or fixes them both; and then it contributes either $2$ or $0$, respectively, to the same count for $\iota\circ\phi$.  By swapping the roles of $\phi$ and $\iota\circ\phi$ as needed, we will assume that $\phi$ fixes at most half of these pairs, which means at most one pair since $k \leq 3$.  Again $\#\Fix(\phi)$ cannot be $0$, so $\phi$ must fix exactly one pair, say $\pi^{-1}(p_1)$ without loss of generality.  Then
\begin{align*}
\Fix(\phi) &= \pi^{-1}(p_1), &
\Fix(\iota\circ\phi) &= \bigcup_{i=2}^k \pi^{-1}(p_k).
\end{align*}

Each fixed point of an Anosov map is hyperbolic and so contributes $\pm1$ to the Lefschetz number, and by symmetry the points of any fixed pair $\pi^{-1}(p_i)$ are each counted with the same sign.  This means by the Lefschetz fixed point theorem that 
\[ \left|2 - \tr(\phi_*)\right| = \#\Fix(\phi) = 2, \]
but $\phi_*$ cannot have trace $0$, so we must have $\tr(\phi_*) = 4$.  The involution $\iota$ acts as $-1$ on $H_1(T^2)$, so it follows that $\iota\circ\phi$ has Lefschetz number
\[ \Lambda(\iota\circ\phi) = 2 - \tr\big( (\iota\circ\phi)_* \big) = 2 + \tr(\phi_*) = 6. \]
But $\iota\circ\phi$ has $2(k-1) \leq 4$ fixed points, which each contribute $\pm1$ to its Lefschetz number, so in fact $|\Lambda(\iota\circ\phi)| \leq 4$ and we have a contradiction.
\end{proof}

\begin{corollary} \label{cor:order-4}
Let $K \subset S^1\times S^2$ be a hyperbolic knot of order at most $4$.  Then $K$ has no nontrivial L-space surgeries.
\end{corollary}

\begin{proof}
Suppposing that $K$ does have L-space surgeries, Proposition~\ref{prop:spherical-braid} says that $K$ must be a spherical $n$-braid closure for some $n \leq 4$.  The corresponding braid $\beta$ must be pseudo-Anosov, which is impossible if $n \leq 3$, so we have $n=4$.  Now Theorem~\ref{thm:two-fixed} says that the map
\[ \beta : (S^2, 4) \to (S^2, 4) \]
has exactly two fixed points, and this contradicts Proposition~\ref{prop:4-fpf}.
\end{proof}

\subsection{5-braids}

In contrast with the order-4 case, there are hyperbolic L-space knots of order $5$ in $S^1\times S^2$.  We can identify them all by passing to a branched double cover as before, where this time a carefully chosen lift of the monodromy will have exactly one fixed point, and then puncturing at this point will produce one of a family of fixed-point-free pseudo-Anosov maps that were completely determined by Farber, Reinoso, and Wang \cite{frw-cinquefoil}.

\begin{lemma} \label{lem:5-fpf-lift}
Let $\beta$ be a pseudo-Anosov spherical 5-braid with connected closure, and suppose that $\beta$ induces a map $(S^2,5) \to (S^2,5)$ with exactly two fixed points.  Then there is a point $q \in S^2$ fixed by $\beta$, with associated double cover $\pi : \Sigma \to S^2$ branched at the five marked points and at $q$, and a lift of $\beta$ to a pseudo-Anosov map
\[ \phi : \Sigma \to \Sigma, \]
that satisfies the following properties.
\begin{itemize}
\item The map $\phi$ commutes with the covering involution $\iota : \Sigma \to \Sigma$.
\item The unique preimage $\bar{q}$ of $q$ is the only fixed point of $\phi$.
\item The invariant foliations $\cF_*$ of $\phi$ have a 4-pronged singularity at $\bar{q}$.
\item Each of $\cF_*$ has two 3-pronged singularities that are exchanged by $\phi$.
\end{itemize}
\end{lemma}

\begin{proof}
If the invariant foliations $\cF^\beta_*$ have $k \geq 0$ singularities away from the marked points with prong counts $a_1\geq \dots \geq a_k \geq 3$, then Lemma~\ref{lem:sum-prongs} says that $\sum_i (a_i-2) = 1$.  Each summand $a_i-2$ is a positive integer, so the only possible solution is that $k=1$ and $a_1=3$: the invariant foliations $\cF^\beta_*$ each have exactly one singular point $p$, with three prongs.  Then $\beta$ fixes these foliations and so sends $p$ to a 3-pronged singular point, which can only be $p$ again.  This means that $p$ is a fixed point of $\beta$, and we let $q \neq p$ be the other fixed point of $\beta$.

We now form the branched double cover $\pi: \Sigma \to S^2$ as above, with branch set the five marked points plus $q$, and lift $\beta$ to a pseudo-Anosov $\phi: \Sigma \to \Sigma$ with invariant foliations $\cF_*$; we have $\cF_* = \pi^*(\cF^\beta_*)$ away from the branch locus.  Then $\phi$ commutes with the covering involution $\iota$, and the other possible lift of $\beta$ is $\phi' = \iota \circ \phi$.  For any point $x \in \Sigma$ not in the preimage of the marked points, each of $\phi$ and $\phi'$ permute the preimage $\pi^{-1}(x)$; in particular if $\bar{q} \in \Sigma$ is the unique point of $\pi^{-1}(q)$, then
\[ \phi(\bar{q}) = \phi'(\bar{q}) = \bar{q}. \]
Since $q$ was a smooth point of the foliations $\cF^\beta_*$, we see that $\bar{q}$ is a 4-pronged singular point of the lifted foliations $\cF_*$ on $\Sigma$.

Meanwhile, if $x$ is a fixed point of $\phi$ then it cannot lie in the preimage of the marked points, and we have
\[ \beta\big(\pi(x)\big) = \pi\big(\phi(x)\big) = \pi(x), \]
so $\pi(x)$ must be a fixed point of $\beta$, hence $\pi(x) \in \{p,q\}$.  The same is true for the fixed points of $\phi'$.  We have already seen that both maps fix $\bar{q}$.  If $\phi$ exchanges the two points of $\pi^{-1}(p)$, which are precisely the 3-pronged singular points of $\cF_*$, then we are done.  Otherwise $\phi' = \iota \circ \phi$ will exchange these points, and we use $\phi'$ in place of $\phi$ to conclude.
\end{proof}

\begin{proposition} \label{prop:5braid-lspace}
Let $\beta$ be a pseudo-Anosov spherical 5-braid with connected closure, and suppose that $\beta$ induces a map $(S^2,5) \to (S^2,5)$ with exactly two fixed points.  Then either $\beta$ or its inverse is conjugate to the spherical braid
\[ \beta_n = (\sigma_1\sigma_2\sigma_3\sigma_4)^2\sigma_4^{2n} \quad\text{or}\quad \Delta^2\beta_n \]
for some integer $n \geq 1$.
\end{proposition}

\begin{proof}
Lemma~\ref{lem:5-fpf-lift} gives us a point $q \in S^2$, a branched double cover $\pi : \Sigma \to S^2$ with covering involution $\iota$, and a lift of $\beta$ to a pseudo-Anosov map
\[ \phi: \Sigma \to \Sigma \]
fixing only the preimage $\bar{q}$ of $q$.  We can puncture $\Sigma$ and $S^2$ at $\bar{q}$ and at $q$ respectively, blow up at this puncture, and add a boundary component to each to get a fixed-point-free pseudo-Anosov
\[ \bar\phi: \bar\Sigma \to \bar\Sigma, \qquad \bar\Sigma \cong S^1_{2,0} \]
lifting the corresponding braid $\bar\beta$ on the marked disk $S^1_{0,5}$.

This turns out to be precisely the setup studied by Farber, Reinoso, and Wang \cite{frw-cinquefoil}.  The invariant foliations of $\bar\beta$ have two boundary prongs, one prong at each of the five marked points, and a single 3-pronged interior singularity, so $\bar\beta$ is conjugate to a pseudo-Anosov map carried by a specific train track that they call ``the Peacock'' \cite[Theorem~4.2]{frw-cinquefoil}.  Since $\bar\beta$ is carried by the Peacock and lifts to the fixed-point-free map $\bar\phi$, they subsequently proved that it is conjugate as a braid (now on the disk) to 
\[ \Delta^{2\ell}\bar\beta_k^{\pm1}, \qquad \bar\beta_k = (\sigma_1\sigma_2\sigma_3\sigma_4)^2\sigma_4^{k+2} \in B_5(D^2) \]
for some integers $\ell,k\in \Z$ with $k \geq 0$ \cite[Proposition~4.6]{frw-cinquefoil}.  Here
\[ \Delta^2 = (\sigma_1\sigma_2\sigma_3\sigma_4)^5 \]
denotes a full twist on all five strands.  (We note that our $\bar\beta_k$ is not the same as the braid referred to as $\beta_k$ in \cite[Proposition~4.4]{frw-cinquefoil}, but rather it is the isotopic braid denoted by $\beta'_k$ in the proof of \cite[Proposition~4.5]{frw-cinquefoil}.)

Finally, we obtained the braid $\bar\beta \in B_5(D^2)$ from our spherical braid $\beta$ by removing the fixed point $q$ from our original sphere and compactifying it to get a braid in $D^2$.  We thus recover $\beta$ from $\bar\beta$ by attaching another disk to $D^2$ along its boundary, and the squared twists $\Delta^4$ are trivial in $B_5(S^2)$, so we conclude that
\[ \beta = (\sigma_1\sigma_2\sigma_3\sigma_4)^2\sigma_4^{k+2} \text{ or } \Delta^2 (\sigma_1\sigma_2\sigma_3\sigma_4)^2\sigma_4^{k+2} \]
up to conjugacy.  If $k$ is odd then these braids do not permute the marked points transitively---if $\sigma_i$ exchanges points labeled $i$ and $i+1$ then the odd-numbered points form one orbit, and the even-numbered marked points form another---so $k$ must be even and $\beta$ has the claimed form with $n = (k+2)/2$.
\end{proof}

\begin{proposition} \label{prop:lspace-order-5}
Let $K \subset S^1 \times S^2$ be a hyperbolic knot of order $5$.  Then $K$ is an L-space knot if and only if its exterior is homeomorphic to that of the spherical braid closure
\[ \widehat{\beta_n}, \qquad \beta_n = (\sigma_4\sigma_3\sigma_2\sigma_1)^2 \sigma_4^{2n} \]
for some integer $n \geq 1$.
\end{proposition}

\begin{proof}
Suppose that $K$ is an L-space knot.  Then it must be isotopic to a spherical 5-braid closure by Proposition~\ref{prop:spherical-braid}, and if we let $\beta \in B_5(S^2)$ be a braid with closure $K$ then Theorem~\ref{thm:two-fixed} says that the action
\[ \beta : (S^2, 5) \to (S^2, 5) \]
has exactly two fixed points.  Now Proposition~\ref{prop:5braid-lspace} says that the exterior $E_K$ of $K$ is homeomorphic to the exterior of the closure of one of $\beta_n$, $\Delta^2\beta_n$, $\beta_n^{-1}$, or $(\Delta^2\beta_n)^{-1} = \Delta^2\beta_n^{-1}$ for some integer $n \geq 1$.  In fact, for fixed $n$ these four closures all have homeomorphic exteriors: certainly $\widehat{\beta_n}$ and $\widehat{\beta_n^{-1}}$ do, albeit with opposite orientations, and then $\widehat{\beta}$ and $\widehat{\Delta^2\beta}$ always have homeomorphic exteriors as shown in Figure~\ref{fig:twist-homeomorphism}.
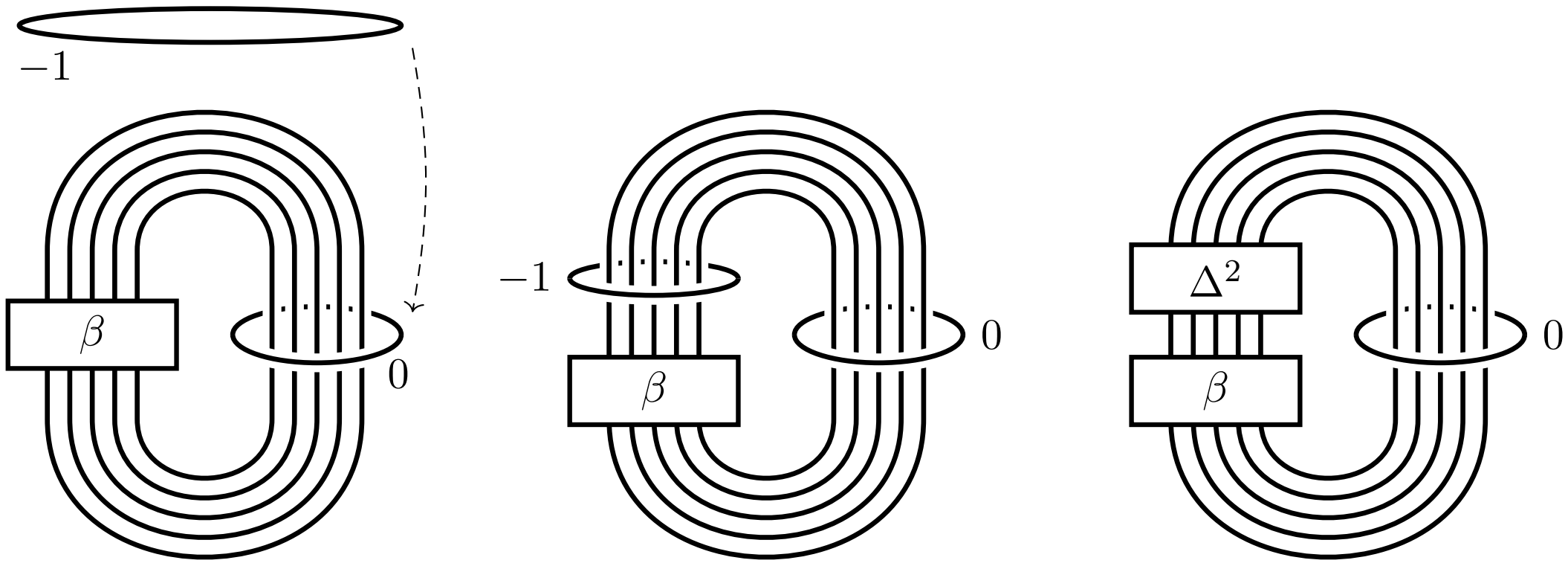
\begin{figure}
\begin{tikzpicture}
\begin{scope}
\draw[link] (0.45,3.5) ellipse (1.7 and 0.15) ++(210:1.7 and 0.15) node[below,black] {$-1$};
\draw[link] (1.4,0.75) ellipse (0.75 and 0.25) ++(-15:0.75 and 0.25) node[below,black] {$0$};
\foreach \i in {1,...,5} {
  \draw[link,looseness=1.5] (-\i/5,0) -- ++(0,1.5) to[out=90,in=90] ++(0.8+0.4*\i,0) -- ++(0,-1.5) to[out=270,in=270] cycle;
}
\draw[link] (1.4,0.75) ++(0.75,0) arc (0:-180:0.75 and 0.25);
\draw[very thick, fill=white] (-0.6,0.75) coordinate (blabel) ++(-0.75,-0.3) rectangle ++(1.5,0.6);
\node at (blabel) {$\beta$};
\draw[thin, ->, densely dashed] (2.25,3.3) to[bend left=10] (2.25,0.95);
\end{scope}
\begin{scope}[xshift=5cm]
\draw[link] (-0.6,1.25) ellipse (0.75 and 0.15) ++(-0.75,0) node[left,black] {$-1$};
\draw[link] (1.4,0.75) ellipse (0.75 and 0.25) ++(0.75,0) node[right,black] {$0$};
\foreach \i in {1,...,5} {
  \draw[link,looseness=1.5] (-\i/5,0) -- ++(0,1.5) to[out=90,in=90] ++(0.8+0.4*\i,0) -- ++(0,-1.5) to[out=270,in=270] cycle;
}
\draw[link] (1.4,0.75) ++(0.75,0) arc (0:-180:0.75 and 0.25);
\draw[link] (-0.6,1.25) ++(0.75,0) arc (0:-180:0.75 and 0.15);
\draw[very thick, fill=white] (-0.6,0.25) coordinate (blabel) ++(-0.75,-0.3) rectangle ++(1.5,0.6);
\node at (blabel) {$\beta$};
\end{scope}
\begin{scope}[xshift=10cm]
\draw[link] (1.4,0.75) ellipse (0.75 and 0.25) ++(0.75,0) node[right,black] {$0$};
\foreach \i in {1,...,5} {
  \draw[link,looseness=1.5] (-\i/5,0) -- ++(0,1.5) to[out=90,in=90] ++(0.8+0.4*\i,0) -- ++(0,-1.5) to[out=270,in=270] cycle;
}
\draw[link] (1.4,0.75) ++(0.75,0) arc (0:-180:0.75 and 0.25);
\draw[very thick, fill=white] (-0.6,0.25) coordinate (blabel) ++(-0.75,-0.3) rectangle ++(1.5,0.6);
\draw[very thick, fill=white] (-0.6,1.25) coordinate (dlabel) ++(-0.75,-0.3) rectangle ++(1.5,0.6);
\node at (blabel) {$\beta$};
\node at (dlabel) {$\Delta^2$};
\end{scope}
\end{tikzpicture}
\caption{A self-homeomorphism of $S^1\times S^2$ taking the closure of $\beta$ to the closure of $\Delta^2\beta$, by first performing a handleslide and then a Rolfsen twist.}
\label{fig:twist-homeomorphism}
\end{figure}
(See \S\ref{ssec:isotopy-remark} for more about knots in $S^1\times S^2$ with homeomorphic complements.)

Conversely, suppose that the exterior $E_K$ of $K$ is homeomorphic to the exterior of $\widehat{\beta_n}$ for some $n \geq 1$.  The closure $\widehat{\beta_n}$ is a twisted torus knot, denoted $T(5,2;2,n)$ by Gillespie, who proved in \cite[Theorem~1.4]{gillespie} that its exterior is a \emph{generalized solid torus}.  In turn, this means by \cite[Proposition~7.1]{rasmussen-rasmussen} and \cite[Theorem~1.6]{rasmussen-rasmussen} that every Dehn filling of $E_K$ except for the meridional filling $E_K(\mu_K) \cong S^1\times S^2$ is an L-space.
\end{proof}

\begin{proof}[Proof of Theorem~\ref{thm:main-lspace-order-5}]
A hyperbolic L-space knot $K \subset S^1\times S^2$ cannot have order less than $5$ by Corollary~\ref{cor:order-4}, and if it has order $5$ then its complement must be homeomorphic to that of one of the specified twisted torus knots by Proposition~\ref{prop:lspace-order-5}.
\end{proof}

\subsection{A remark on homeomorphism versus isotopy} \label{ssec:isotopy-remark}

Gabai \cite[Corollary~2.3]{gabai-foliations2} proved that knots in $S^1\times S^2$ that are not contained in a 3-ball, such as spherical braid closures, are determined by their complements, so two such braid closures $K$ and $K'$ have homeomorphic complements if and only if there is a homeomorphism of $S^1\times S^2$ taking $K$ to $K'$.  

The mapping class group of $S^1\times S^2$ was described by Gluck \cite[Theorem~2]{gluck}: it is isomorphic to $\Z/2\Z \times \Z/2\Z \times \Z/2\Z$, because there is a split surjection
\[ \Phi: \Mod(S^1\times S^2) \to \underbrace{\Aut(H_1(S^1\times S^2;\Z))}_{=\Aut(\Z) \cong \Z/2\Z} \times \underbrace{\Aut(H_2(S^1\times S^2;\Z))}_{=\Aut(\Z) \cong \Z/2\Z} \]
with kernel $\Z/2\Z$.  If we identify $S^1 \cong \R/2\pi\Z$ and $S^2$ as the unit sphere in $\R^3$, and we let $\rho_t:  S^2 \to S^2$ be rotation by $t$ about the $z$-axis in $\R^3$, then the following maps generate $\ker(\Phi)$ and the $\Aut(H_1)$ and $\Aut(H_2)$ factors, respectively:
\begin{enumerate}
\item the map $a(t,p) = (t, \rho_t(p))$, which sends $\hat\beta$ to $\widehat{\Delta^2\beta}$;
\item the involution $b(t,p) = (-t,p)$, which sends $\hat\beta$ to $\widehat{\beta^{-1}}$;
\item and the involution $c(t,p) = (-t,\rho_{yz}(p))$, where $\rho_{yz}$ is reflection across the $yz$-plane.
\end{enumerate}
Taking our spherical braid $\beta = \sigma_{i_1}\sigma_{i_2}\dots\sigma_{i_k}$ to act on $S^2$ with marked points that lie in the $yz$-plane near the north pole, the map $c$ sends the braid closure $\hat\beta$ to the closure of
\[ \beta' = \sigma_{i_1}^{-1} \sigma_{i_2}^{-1} \dots \sigma_{i_k}^{-1}. \]

In the special case where $\beta$ is the spherical braid
\[ \beta_\ell = (\sigma_4\sigma_3\sigma_2\sigma_1)^2 \sigma_4^\ell \in B_5(S^2), \]
we note from the spherical braid relation $\sigma_4\sigma_3\sigma_2\sigma_1 \cdot \sigma_1\sigma_2\sigma_3\sigma_4 = 1$ that
\[ \beta' = (\sigma_4^{-1}\sigma_3^{-1}\sigma_2^{-1}\sigma_1^{-1})^2 \sigma_4^{-\ell} = (\sigma_4 \sigma_3\sigma_2\sigma_1)^2 \sigma_4^{-\ell} = \beta_{-\ell}. \]
Thus if $K_\ell$ is the braid closure of $\beta_\ell$, then the $\Mod(S^1\times S^2)$-orbit of $K_\ell$ consists of the closures of
\[ \beta^{\vphantom{-1}}_\ell, \ \beta_\ell^{-1},\ \beta^{\vphantom{-1}}_{-\ell},\ \beta_{-\ell}^{-1} \]
and $\Delta^2$ times any of these.  Moreover, the oriented mapping class group $\Mod^+(S^1\times S^2)$ is generated by $a$ and $bc$, so the $\Mod^+(S^1\times S^2)$-orbit of $K_\ell$ consists only of the closures of
\[ \beta^{\vphantom{-1}}_\ell,\ \beta^{-1}_{-\ell},\ \Delta^2\beta^{\vphantom{-1}}_\ell,\ \Delta^2\beta^{-1}_{-\ell}. \]
These braid closures are therefore the only knots in $S^1\times S^2$ up to isotopy whose complements are orientation-preserving homeomorphic to that of $K_\ell = \widehat{\beta_\ell}$.

\section{Lens space surgeries} \label{sec:lens-surgeries}

For each $n \geq 0$, we let $K_n \subset S^1\times S^2$ be the closure of the spherical 5-braid
\[ \beta_n = (\sigma_4\sigma_3\sigma_2\sigma_1)^2 \sigma_4^{2n} \in B_5(S^2), \]
so that by Proposition~\ref{prop:lspace-order-5}, any order-5 hyperbolic L-space knot in $S^1\times S^2$ has the same exterior as some $K_n$ where $n \geq 1$.

We recall that a knot $K \subset Y$ has \emph{tunnel number one} if there is a properly embedded arc $\gamma \subset Y \setminus N(K)$ whose complement is homeomorphic to a handlebody of genus two.  The arc $\gamma$ is then called an unknotting tunnel for $K$.

\begin{lemma} \label{lem:tunnel-number-one}
For each $n \geq 0$, the knot $K_n = \widehat{\beta_n} \subset S^1\times S^2$ has tunnel number one.
\end{lemma}

\begin{proof}
We let $\gamma_n$ be a properly embedded arc in the exterior $E_{K_n} = (S^1 \times S^2) \setminus N(K_n)$ that connects the fourth and fifth braid strands just below the $\sigma_4^{2n}$ twist region, as shown on the left side of Figure~\ref{fig:tunnel-number-one}.  We then let
\[ Y_n = E_{K_n} \setminus N(\gamma_n), \]
and our goal is to show that $Y_n$ is homeomorphic to a genus-two handlebody.
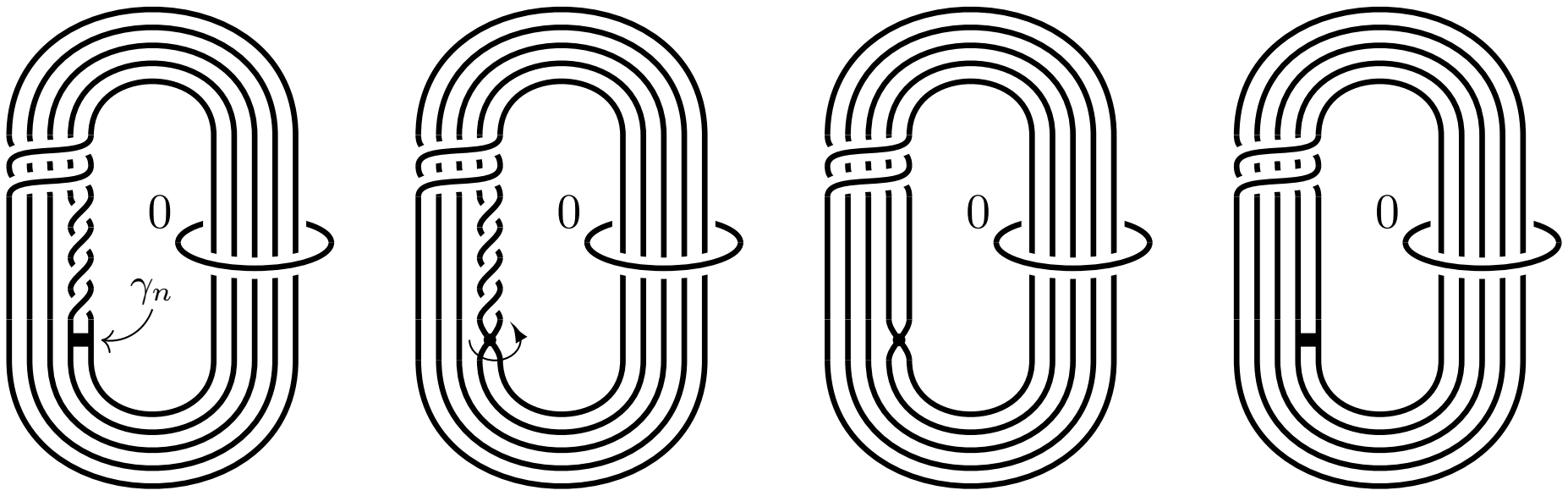
\begin{figure}
\begin{tikzpicture}[scale=0.8]
\begin{scope}
\draw[link] (1.4,1.15) ellipse (0.75 and 0.25) ++(165:0.75 and 0.25) node[above left,inner sep=1pt,black] {$0$};
\foreach \i in {1,...,5} {
  \draw[link,looseness=1.5] (-\i/5,0) coordinate (a\i) ++(0,2.2) coordinate (b\i) to[out=90,in=90] ++(0.8+0.4*\i,0) -- ++(0,-2.2) to[out=270,in=270] (a\i) -- ++(0,0.4);
}
\draw[link] (1.4,1.15) ++(0.75,0) arc (0:-180:0.75 and 0.25);
\foreach \i in {2,...,5} {
  \draw[link,looseness=1.5] (b\i) \foreach \j in {1,2} { to[out=270,in=90] ++(0.2,-0.3) ++(-0.2,0) } coordinate (c\i);
}
\draw[link,looseness=0.75] (b1) to[out=270,in=90] ++(-0.8,-0.3) ++(0.8,0) to[out=270,in=90] ++(-0.8,-0.3);
\foreach \i in {3,4,5} \draw[link] (c\i) -- ++(0,-1.2);
\draw[link,looseness=0.75] (c2) \foreach \i in {1,2,3,4} { to[out=270,in=90] ++(0.2,-0.3) ++(-0.2,0) };
\draw[link,looseness=0.75] (c2) \foreach \i in {1,2,3,4} { ++(0.2,0) to[out=270,in=90] ++(-0.2,-0.3) };
\draw[line width=3pt] (a2) ++(0,0.2) -- ++(0.2,0) ++(0.1,0) coordinate (gamma);
\draw[thin,->] (gamma) ++(0.5,0.3) node[above,inner sep=1pt] {\footnotesize$\gamma_n$} to[bend left=40] (gamma);
\end{scope}
\begin{scope}[xshift=4cm]
\draw[link] (1.4,1.15) ellipse (0.75 and 0.25) ++(165:0.75 and 0.25) node[above left,inner sep=1pt,black] {$0$};
\foreach \i in {1,...,5} {
  \draw[link,looseness=1.5] (-\i/5,0) coordinate (a\i) ++(0,2.2) coordinate (b\i) to[out=90,in=90] ++(0.8+0.4*\i,0) -- ++(0,-2.2) to[out=270,in=270] (a\i);
}
\foreach \i in {3,4,5} \draw[link] (a\i) -- ++(0,0.4);
\draw[link] (1.4,1.15) ++(0.75,0) arc (0:-180:0.75 and 0.25);
\foreach \i in {2,...,5} {
  \draw[link,looseness=1.5] (b\i) \foreach \j in {1,2} { to[out=270,in=90] ++(0.2,-0.3) ++(-0.2,0) } coordinate (c\i);
}
\draw[link,looseness=0.75] (b1) to[out=270,in=90] ++(-0.8,-0.3) ++(0.8,0) to[out=270,in=90] ++(-0.8,-0.3);
\foreach \i in {3,4,5} \draw[link] (c\i) -- ++(0,-1.2);
\draw[link,looseness=0.75] (c2) \foreach \i in {1,2,3,4} { to[out=270,in=90] ++(0.2,-0.3) ++(-0.2,0) };
\draw[link,looseness=0.75] (c2) \foreach \i in {1,2,3,4} { ++(0.2,0) to[out=270,in=90] ++(-0.2,-0.3) };
\draw[line width=1.25pt,looseness=0.75] (a2) to[out=90,in=270] ++(0.2,0.4);
\draw[line width=1.25pt,looseness=0.75] (a1) to[out=90,in=270] ++(-0.2,0.4);
\draw[black,fill=black] (a2) ++(0.1,0.2) coordinate (v) circle (1.25pt);
\draw[thin,-latex] (v) ++(-0.2,0) arc (180:405:0.25 and 0.2) -- ++(120:0.01);
\end{scope}
\begin{scope}[xshift=8cm]
\draw[link] (1.4,1.15) ellipse (0.75 and 0.25) ++(165:0.75 and 0.25) node[above left,inner sep=1pt,black] {$0$};
\foreach \i in {1,...,5} {
  \draw[link,looseness=1.5] (-\i/5,0) coordinate (a\i) ++(0,2.2) coordinate (b\i) to[out=90,in=90] ++(0.8+0.4*\i,0) -- ++(0,-2.2) to[out=270,in=270] (a\i);
}
\foreach \i in {3,4,5} \draw[link] (a\i) -- ++(0,0.4);
\draw[link] (1.4,1.15) ++(0.75,0) arc (0:-180:0.75 and 0.25);
\foreach \i in {2,...,5} {
  \draw[link,looseness=1.5] (b\i) \foreach \j in {1,2} { to[out=270,in=90] ++(0.2,-0.3) ++(-0.2,0) } coordinate (c\i);
}
\draw[link,looseness=0.75] (b1) to[out=270,in=90] ++(-0.8,-0.3) ++(0.8,0) to[out=270,in=90] ++(-0.8,-0.3);
\foreach \i in {3,4,5} \draw[link] (c\i) -- ++(0,-1.2);
\draw[link,looseness=0.75] (c2) -- ++(0,-1.2) ++(0.2,0) -- ++(0,1.2);
\draw[line width=1.25pt,looseness=0.75] (a2) to[out=90,in=270] ++(0.2,0.4);
\draw[line width=1.25pt,looseness=0.75] (a1) to[out=90,in=270] ++(-0.2,0.4);
\draw[black,fill=black] (a2) ++(0.1,0.2) circle (1.25pt);
\end{scope}
\begin{scope}[xshift=12cm]
\draw[link] (1.4,1.15) ellipse (0.75 and 0.25) ++(165:0.75 and 0.25) node[above left,inner sep=1pt,black] {$0$};
\foreach \i in {1,...,5} {
  \draw[link,looseness=1.5] (-\i/5,0) coordinate (a\i) ++(0,2.2) coordinate (b\i) to[out=90,in=90] ++(0.8+0.4*\i,0) -- ++(0,-2.2) to[out=270,in=270] (a\i) -- ++(0,0.4);
}
\draw[link] (1.4,1.15) ++(0.75,0) arc (0:-180:0.75 and 0.25);
\foreach \i in {2,...,5} {
  \draw[link,looseness=1.5] (b\i) \foreach \j in {1,2} { to[out=270,in=90] ++(0.2,-0.3) ++(-0.2,0) } coordinate (c\i);
}
\draw[link,looseness=0.75] (b1) to[out=270,in=90] ++(-0.8,-0.3) ++(0.8,0) to[out=270,in=90] ++(-0.8,-0.3);
\foreach \i in {3,4,5} \draw[link] (c\i) -- ++(0,-1.2);
\draw[link,looseness=0.75] (c2) -- ++(0,-1.2) ++(0.2,0) -- ++(0,1.2);
\draw[line width=3pt] (a2) ++(0,0.2) -- ++(0.2,0);
\end{scope}

\end{tikzpicture}
\caption{Removing the arc $\gamma_n$ from the exterior of $K_n \subset S^1\times S^2$ gives a manifold whose homeomorphism type is independent of $n$.}
\label{fig:tunnel-number-one}
\end{figure}

In the case $n=0$, we observe that $K_0$ is a torus knot, which we can place on a Heegaard torus $T$ for $S^1\times S^2$ so that the arc $\gamma_0$ also lies on that torus.  Then $Y_0$ consists of two solid tori, one on either side of $T$, glued together along a thickening of the complement of $K_0 \cup \gamma_0$ inside $T$.  This last complement is simply a disk, since $T \setminus K_0$ is an annulus in which $\gamma_0$ is non-separating, so $Y_0$ is homeomorphic to a boundary connected sum of two solid tori, which is a genus-two handlebody.

In the general case, it will suffice to show that $Y_n$ is homeomorphic to $Y_0$; this is illustrated in the rest of Figure~\ref{fig:tunnel-number-one}.  Namely, we can contract $\gamma_n$ to a point, turning $K_n$ into a singular knot; rotate the strands through this point to undo all $n$ of the full twists; and finally expand the singular point back into the unknotting tunnel $\gamma_0$ for $K_0$.  These operations change the homeomorphism type of $K_n \cup \gamma_n$, but not of its complement $Y_n$, so we conclude that $Y_n \cong Y_0$ is a genus-two handlebody after all.
\end{proof}

The following theorem is a strengthening of Theorem~\ref{thm:main-doubly-primitive} and hence immediately implies the latter.

\begin{theorem} \label{thm:only-lens-space-knot}
Let $K \subset S^1 \times S^2$ be a hyperbolic knot of order at most $5$.  If $K$ has a nontrivial lens space surgery, then its exterior is homeomorphic to the exterior of
\[ K_1 = \widehat{\beta_1} = \left((\sigma_4\sigma_3\sigma_2\sigma_1)^2\sigma_4^2\right)^{\wedge} \subset S^1\times S^2. \]
\end{theorem}

\begin{proof}
Lens spaces are L-spaces, so $K$ is an L-space knot and Theorem~\ref{thm:main-lspace-order-5} says that there is a homeomorphism
\[ (S^1\times S^2) \setminus N(K_n) \cong (S^1 \times S^2) \setminus N(K) \]
for some integer $n \geq 1$.  It follows that $K$ has order $5$.  This homeomorphism carries the unknotting tunnel $\gamma_n$ for $K_n$ to an unknotting tunnel for $K$, so $K$ also has tunnel number one.

We recall that since $K$ is hyperbolic, the lens space slope must be longitudinal: both this slope and the meridian give cyclic fillings of the knot exterior, hence these slopes have distance one by the cyclic surgery theorem \cite{cgls}.  Since $K$ has order $5$, it follows that the resulting lens space $L$ has first homology of order $25$.

Li, Moriah, and Pinsky \cite[Theorem~7]{li-moriah-pinsky} proved that tunnel number one knots in $S^1\times S^2$ satisfy the Berge conjecture.  Concretely, this means that if $K$ has a nontrivial lens space surgery then it must be doubly primitive.  But Baker, Buck, and Lecuona \cite[Theorem~1.13]{baker-buck-lecuona} classified doubly primitive knots in $S^1\times S^2$, and found exactly three of order $5$, up to homeomorphism; of these knots, shown in \cite[Figure~1]{baker-buck-lecuona}, two are in fact isotopic and the third is orientation-reversing homeomorphic to the others.
\end{proof}

\begin{remark}
The cited theorem \cite[Theorem~1.13]{baker-buck-lecuona} relies (via \cite[Theorem~1.8]{baker-buck-lecuona}) on unpublished work of Cebanu that claims to classify the homology classes of order $m$ in lens spaces $L(m^2,q)$ that have simple knots of genus $0$.  The claimed list is stated as \cite[Conjecture~4.8.1]{cebanu}, and while it is not proved in \cite{cebanu}, it is at least verified for $m \leq 500$ as \cite[Proposition~4.8.3]{cebanu}; the case $m=5$ suffices for our purposes.  In any case, this classification was recently completed by Greene, Liang, and Luecke \cite[Theorem~1.5]{greene-liang-luecke} by different methods.
\end{remark}

\section{L-space satellite patterns} \label{sec:satellite}

Recall that a knot $P \subset S^1\times D^2$ is called an \emph{L-space pattern} if its exterior has incompressible boundary, and if there is some companion knot $C \subset S^3$ such that the satellite $P(C)$ is an L-space knot.  Theorem~\ref{thm:lspace-pattern-braided} (originally \cite[Theorem~1.17]{baker-motegi-twist}) says that $P$ must then be isotopic to a braid closure.  Our goal in this section is to prove Theorem~\ref{thm:satellite-pattern-fixed-main}, which asserts that the corresponding \emph{spherical} braid acts on $S^2$ with exactly two fixed points.

Throughout this section we will fix an embedding $\iota : (D^2,n) \hookrightarrow (S^2,n)$ and hence a surjection
\[ \iota_*: B_n(D^2) \twoheadrightarrow B_n(S^2). \]
Then given any braid $\beta \in B_n(D^2)$ with closure $\hat\beta \in S^1\times D^2$, the image
\[ (\mathrm{id} \times \iota)(\hat\beta) \subset S^1 \times S^2 \]
is naturally identified with the closure of the spherical braid $\iota_*(\beta)$.

Given an L-space pattern $P \subset S^1 \times D^2$ as above, we let
\[ P_\infty \subset S^1 \times S^2 \]
be the image of $P$ after Dehn filling $S^1\times D^2$ along $\{1\} \times \partial D^2 \subset \partial(S^1\times D^2)$.  Equivalently, the knot $P_\infty$ is the image of $P$ under the map $\mathrm{id} \times \iota$, so if $P$ is the closure of a braid $\beta$ then we have
\[ P_\infty = (\mathrm{id} \times \iota)(\hat\beta) = \widehat{\iota_*(\beta)}. \]

\begin{lemma} \label{lem:lspace-pattern-infty}
Let $P \subset S^1\times D^2$ be an L-space pattern.  Then the corresponding knot $P_\infty \subset S^1\times S^2$ is an L-space knot.
\end{lemma}

\begin{proof}
We form a twist family $P_n$ of knots in $S^3$ by taking a standard embedding
\[ i : S^1\times D^2 \hookrightarrow S^3 \]
with image a neighborhood of the unknot, sending $\{1\} \times \partial D^2$ and $S^1 \times \{1\}$ to a meridian and longitude of the unknot respectively, and then letting
\[ c \subset S^3 \setminus i(S^1\times D^2) \]
be a push-off of the meridian $i(\{1\}\times \partial D^2)$.  The curve $c$ is also unknotted in $S^3$, so for any integer $n$ we have $S^3_{-1/n}(c) \cong S^3$, and we let  
\[ P_n \subset S^3 \]
be the image of $i(P)$ after this $-\frac{1}{n}$-surgery on $c$.  (For example, we have $P_0 = P(U)$.)

Hom \cite[Proposition~3.3]{hom-satellites} proved that if $P(C)$ is an L-space knot for some companion $C$, then $P_n$ is an L-space knot for all $n \geq 1-2g(C)$.  (This proposition assumes \cite[Conjecture~3.2]{hom-satellites}, which was proved as \cite[Theorem~1.14]{hrw}.)  Since infinitely many of the $P_n$ are L-space knots, Baker and Motegi \cite[Theorem~1.13(ii)]{baker-motegi-twist} proved that $P_\infty$ must be as well.
\end{proof}

\begin{proof}[Proof of Theorem~\ref{thm:satellite-pattern-fixed-main}]
Write the given L-space pattern $P \subset S^1\times D^2$ as the closure of a braid $\beta \in B_n(D^2)$.  Then Lemma~\ref{lem:lspace-pattern-infty} says that the spherical braid closure
\[ \widehat{ \iota_*(\beta) } = P_\infty \subset S^1\times S^2 \]
is also an L-space knot, so Theorem~\ref{thm:hfsymp-computation} immediately tells us that the action of $\iota_*(\beta)$ on $(S^2,n)$ has exactly two fixed points when isotoped into standard form.
\end{proof}

\bibliographystyle{myalpha}
\bibliography{References}

\end{document}